\documentclass{amsart}

\usepackage[utf8]{inputenc}
\usepackage[T1]{fontenc}
\usepackage{mathrsfs} 
\usepackage{amsmath, amssymb, amsfonts}
\usepackage{graphicx}
\usepackage[english]{babel}
\usepackage{tikz-cd}
\usepackage{hyperref}
\hypersetup{colorlinks=true, linkcolor=blue, citecolor=blue}
\newtheorem{theorem}{Theorem}[section]
\newtheorem{lemma}[theorem]{Lemma}
\newtheorem{proposition}[theorem]{Proposition}
\newtheorem{corollary}[theorem]{Corollary}
\newtheorem{definition}[theorem]{Definition}

\newtheorem{remark}[theorem]{Remark}
\newtheorem{example}[theorem]{Example}

\DeclareMathOperator{\Hom}{Hom}
\DeclareMathOperator{\Ext}{Ext}

\begin{document}

\title{Preradical-Induced Structures in Extriangulated Categories}

\author{Frank Murphy-Hernandez}
\address{Facultad de Ciencias, UNAM, Mexico City}
\email{murphy@ciencias.unam.mx}

\author{Fernando Cornejo-Montano}
\address{Facultad de Ciencias, UNAM, Mexico City}
\email{frhrc@ciencias.unam.mx}

\date{\today}

\begin{abstract}
We investigate the relationship between preradicals and extriangulated structures from an order-theoretic perspective. For an arbitrary biadditive bifunctor with values in a module category, we characterize the sub-bifunctors induced by preradicals in terms of fully invariant submodules. By extending the classical Raggi interval criterion to simultaneous prescriptions, we obtain an adjoint triple relating preradicals and additive sub-bifunctors. In the extriangulated setting, we introduce the notion of a closed preradical and construct the extriangulated hull of an arbitrary preradical as the least closed preradical dominating it. We prove that this construction defines a closure operator preserving directed suprema and that the hull is obtained through countably many iterations of a composition operator. Moreover, we show that this countable bound is optimal. As an application, we classify the closed preradical-induced sub-bifunctors of the extension bifunctor on finite abelian groups, obtain explicit formulas for the corresponding extriangulated hulls, and establish their relationship with the classical radical hull.
\end{abstract}

\maketitle
\section{Introduction}
\label{sec:introduction}

The study of relative homological structures has its origins in the development of relative homological algebra and finds a natural categorical framework in the theory of exact categories introduced by Quillen \cite{Quillen1973}. More recently, Nakaoka and Palu \cite{Nakaoka2019} introduced extriangulated categories as a simultaneous generalization of exact and triangulated categories, providing a unified setting in which several fundamental constructions of homological algebra can be studied. In this context, the problem of determining which sub-bifunctors of the extension bifunctor induce new extriangulated structures is particularly relevant. The closedness criterion established by Herschend, Liu and Nakaoka \cite{Herschend2021}, together with the classification of extriangulated substructures in terms of Serre subcategories developed by Enomoto \cite{Enomoto2021}, provides a general framework for addressing this problem.

On the other hand, the theory of preradicals constitutes a classical approach to the study of module categories through subfunctors of the identity functor. Its foundations can be found in the works of Stenstr\"om \cite{Stenstrom1975} and Bican, Kepka and N\v{e}mec \cite{Bican1982}. The order-theoretic properties of preradicals were systematically investigated by Raggi, R\'ios Montes, Rinc\'on, Fern\'andez-Alonso and Signoret \cite{Raggi2002,Raggi2004Operators}, whose extremal constructions provide a description of the preradicals taking a prescribed value on a module. Furthermore, Fern\'andez-Alonso and Maga\~na \cite{FernandezAlonsoMagana2016,FernandezAlonsoMagana2020} studied Galois connections between lattices of preradicals arising from adjoint pairs between module categories and from ring epimorphisms. These results motivate the investigation of the relationship between preradicals and relative homological structures from an order-theoretic perspective.

The starting point of the present work is the observation that every preradical $\sigma$ on the category of abelian groups determines a biadditive sub-bifunctor $\mathbb E_\sigma=\sigma\circ\mathbb E$ of the extension bifunctor of an extriangulated category $(\mathcal C,\mathbb E,\mathfrak s)$. Nevertheless, the resulting sub-bifunctor need not be closed, and therefore the restriction of the realization $\mathfrak s$ to $\mathbb E_\sigma$ does not necessarily define an extriangulated structure. This observation leads to two closely related problems: determining which additive sub-bifunctors can be realized through a preradical, and characterizing those preradicals for which the induced sub-bifunctor is closed. Rather than attempting to classify all extriangulated substructures, we focus on those arising from preradicals and investigate the extent to which their homological properties are reflected in the order structure of preradicals.

We first address the realization problem in the more general setting of biadditive bifunctors with values in a category of modules. We show that an additive sub-bifunctor is induced by a preradical if and only if each of its values is a fully invariant submodule of the corresponding value of the original bifunctor. The passage from pointwise full invariance to simultaneous compatibility is made possible by biadditivity. By extending the classical extremal constructions of Raggi and collaborators to arbitrary families of prescribed values, we obtain an interval description of all preradicals inducing a given sub-bifunctor. This construction is valid under suitable set-theoretic conventions even when the prescribed family is indexed by a proper class.

These extremal constructions naturally give rise to an adjoint triple $\alpha_E\dashv\Phi_E\dashv\omega_E$, where $\Phi_E$ sends a preradical $\sigma$ to the sub-bifunctor $\sigma\circ E$. In contrast with the Galois connections arising from adjunctions between module categories, the adjunctions considered here arise from the evaluation of preradicals on the values of a biadditive bifunctor. They provide canonical upper and lower approximations of arbitrary additive sub-bifunctors by preradical-induced ones, as well as canonical extremal representatives of the classes of preradicals inducing the same sub-bifunctor. In the extriangulated setting, the collection of extension groups, which we refer to as the Ext-spectrum, provides a convenient way of describing the equivalence relation determined by this evaluation process.

We subsequently introduce the notion of an $\mathbb E$-closed preradical, namely a preradical whose induced sub-bifunctor is closed. We prove that the class of $\mathbb E$-closed preradicals is stable under pointwise infima and directed suprema. Consequently, every preradical $\sigma$ admits a least $\mathbb E$-closed preradical dominating it, which we call its extriangulated hull and denote by $c_{\mathbb E}(\sigma)$. This construction defines a closure operator on the ordered class of preradicals and provides a reflection onto the class of $\mathbb E$-closed preradicals.

One of the main results of this work is a constructive description of the extriangulated hull. We introduce a one-step composition operator $T_{\mathbb E}$, obtained by adjoining the extension classes required by compositions of selected deflations, and prove that the extriangulated hull is obtained as the pointwise supremum of its finite iterations, that is, $c_{\mathbb E}(\sigma)=\bigvee_{n<\omega}T_{\mathbb E}^{\,n}(\sigma)$. Thus, although the class of preradicals may be proper, the construction of the extriangulated hull requires no iteration beyond the first infinite ordinal. Moreover, we show that this bound is sharp: there exist preradicals for which no finite iteration of the composition operator reaches the extriangulated hull. We also establish the preservation of directed suprema by $c_{\mathbb E}$ and describe its compatibility with the adjoint triple associated with the extension bifunctor.

To illustrate the preceding theory, we investigate the categories of finite abelian $p$-groups and finite abelian groups with their usual exact structures. In the former case, preradical-induced sub-bifunctors admit a description in terms of integer sequences satisfying elementary compatibility conditions. Among these sub-bifunctors, the closed ones are precisely those of the form $p^r\mathbb E$, where $r$ is a nonnegative integer or infinity, with the convention that $p^\infty\mathbb E=0$. Combining these classifications through the primary decomposition of finite abelian groups yields an explicit description of the ordered collection of closed preradical-induced sub-bifunctors and allows us to compute the extriangulated hull of an arbitrary preradical with respect to these categories.

For finite abelian groups and for finite abelian $p$-groups, we also show that every radical is closed. Consequently, the classical radical hull bounds the extriangulated hull from above. An example on finite $p$-groups shows that the inequality can be strict.

Section~\ref{sec:quillen-exact} recalls the preliminaries. Section~\ref{sec:prerad-induced} develops simultaneous Raggi intervals, the adjoint triple and its interpretation via the Ext-spectrum. Section~\ref{sec:closed-preradicals-and-hull} constructs the extriangulated hull and proves the optimality of the countable bound. Section~\ref{sec:finite-abelian-groups} gives the classifications and hull formulas for finite abelian groups and compares the two hulls.

\section{Preliminaries}
\label{sec:quillen-exact}

Throughout this work, rings are associative with identity, modules are unitary left modules, and categories are locally small unless otherwise stated.

\subsection{Extriangulated categories}
\label{sec:exact-extri}

We adopt the terminology and notation of Nakaoka and Palu \cite{Nakaoka2019}.

\begin{definition}
\label{def:extri}
An extriangulated category is a triple $(\mathcal C,\mathbb E,\mathfrak s)$ consisting of an additive category $\mathcal C$, a biadditive bifunctor
\[
\mathbb E\colon
\mathcal C^{\mathrm{op}}\times\mathcal C
\longrightarrow\mathbf{Ab},
\]
and an additive realization $\mathfrak s$ of $\mathbb E$, satisfying the axioms of \cite[Definition~2.12]{Nakaoka2019}.
\end{definition}

An element $\delta\in\mathbb E(C,A)$ is called an $\mathbb E$-extension. We write
\[
A\xrightarrow{x}B\xrightarrow{y}C
\dashrightarrow\delta
\]
for an $\mathbb E$-triangle realizing $\delta$. The underlying pair of composable morphisms is called a conflation, where $x$ is an inflation and $y$ is a deflation.

For morphisms $a\colon A\to A'$ and $c\colon C'\to C$, we write
\[
a_*\delta=\mathbb E(C,a)(\delta),
\qquad
c^*\delta=\mathbb E(c,A)(\delta).
\]
A morphism of $\mathbb E$-extensions
$(a,c)\colon\delta\to\delta'$, with
$\delta\in\mathbb E(C,A)$ and
$\delta'\in\mathbb E(C',A')$, consists of morphisms
$a\colon A\to A'$ and $c\colon C\to C'$ satisfying
\[
a_*\delta=c^*\delta'.
\]

Exact categories with small Yoneda extension groups and triangulated categories are fundamental examples of extriangulated categories. In the former case, $\mathbb E=\Ext^1_{\mathcal C}$, whereas in the latter,
\[
\mathbb E(C,A)=\Hom_{\mathcal C}(C,\Sigma A),
\]
where $\Sigma$ denotes the suspension functor. Moreover, every extension-closed full additive subcategory of an extriangulated category inherits an extriangulated structure. The split extriangulated structure corresponds to $\mathbb E=0$.

Every $\mathbb E$-triangle
\[
A\xrightarrow{x}B\xrightarrow{y}C
\dashrightarrow\delta
\]
induces, for every object $X\in\mathcal C$, exact sequences
\[
\begin{aligned}
\mathcal C(X,A)&\longrightarrow\mathcal C(X,B)
\longrightarrow\mathcal C(X,C)\\
&\xrightarrow{\delta_\sharp}\mathbb E(X,A)
\longrightarrow\mathbb E(X,B)
\longrightarrow\mathbb E(X,C),
\end{aligned}
\]
and
\[
\begin{aligned}
\mathcal C(C,X)&\longrightarrow\mathcal C(B,X)
\longrightarrow\mathcal C(A,X)\\
&\xrightarrow{\delta^\sharp}\mathbb E(C,X)
\longrightarrow\mathbb E(B,X)
\longrightarrow\mathbb E(A,X),
\end{aligned}
\]
where $\delta_\sharp(h)=h^*\delta$ and
$\delta^\sharp(k)=k_*\delta$; see
\cite[Proposition~3.3]{Nakaoka2019}.

In particular, taking $X=C$ in the first sequence, we obtain, for every integer $m$,
\begin{equation}
\label{eq:scalar-lifting}
m\delta=0
\quad\Longleftrightarrow\quad
\exists u\colon C\to B \text{ such that } yu=m1_C.
\end{equation}

Let $\mathbb F\subseteq\mathbb E$ be an additive sub-bifunctor. We denote by $\mathfrak s_{\mathbb F}$ the restriction of $\mathfrak s$ to $\mathbb F$. Conflations realizing elements of $\mathbb F$ are called $\mathbb F$-conflations, and the corresponding inflations and deflations are called $\mathbb F$-inflations and $\mathbb F$-deflations, respectively.

\begin{definition}
\label{def:closed-subfunctor}
An additive sub-bifunctor $\mathbb F\subseteq\mathbb E$ is closed if, for every $\mathbb F$-conflation $A\to B\to C$ and every object $X\in\mathcal C$, the sequences
\[
\mathbb F(X,A)\longrightarrow\mathbb F(X,B)
\longrightarrow\mathbb F(X,C)
\]
and
\[
\mathbb F(C,X)\longrightarrow\mathbb F(B,X)
\longrightarrow\mathbb F(A,X)
\]
are exact at their middle terms.
\end{definition}

The following criterion is the case $n=1$ of the corresponding result for $n$-exangulated categories.

\begin{theorem}[{\cite[Proposition~3.16]{Herschend2021}}]
\label{thm:closed-induces-extri}
Let $(\mathcal C,\mathbb E,\mathfrak s)$ be an extriangulated category and let $\mathbb F\subseteq\mathbb E$ be an additive sub-bifunctor. The following conditions are equivalent:
\begin{enumerate}
    \item $(\mathcal C,\mathbb F,\mathfrak s_{\mathbb F})$
    is an extriangulated category;
    \item $\mathbb F$ is closed;
    \item the class of $\mathbb F$-inflations is closed
    under composition;
    \item the class of $\mathbb F$-deflations is closed
    under composition.
\end{enumerate}
\end{theorem}

\subsection{Preradicals}
\label{sec:prerad}

We recall the basic notions concerning preradicals, following \cite{Bican1982,Stenstrom1975,Raggi2002,Raggi2004Operators}.

\begin{definition}
\label{def:prerad}
A preradical on $R\text{-}\mathbf{Mod}$ is a subfunctor of the identity functor. Equivalently, a preradical $\sigma$ assigns to every $R$-module $M$ a submodule $\sigma(M)\leq M$ such that
\[
f(\sigma(M))\subseteq\sigma(N)
\]
for every $R$-morphism $f\colon M\to N$.
\end{definition}

We denote the ordered collection of preradicals on $R\text{-}\mathbf{Mod}$ by $R\text{-}\mathrm{pr}$. In particular, $\mathbb Z\text{-}\mathrm{pr}$ denotes the class of preradicals over abelian groups.

Every preradical is additive, since its action on morphisms is given by restriction. In particular, under the canonical identification,
\[
\sigma(M\oplus N)=\sigma(M)\oplus\sigma(N).
\]

The pointwise order on $R\text{-}\mathrm{pr}$ is defined by
\[
\sigma\leq\tau
\quad\Longleftrightarrow\quad
\sigma(M)\leq\tau(M)
\]
for every $R$-module $M$. Its least and greatest elements are the zero preradical and the identity preradical, denoted by $0$ and $\mathrm{Id}$, respectively. Meets and joins are computed pointwise:
\[
\left(\bigwedge_{i\in I}\sigma_i\right)(M)
=
\bigcap_{i\in I}\sigma_i(M),
\]
and
\[
\left(\bigvee_{i\in I}\sigma_i\right)(M)
=
\sum_{i\in I}\sigma_i(M).
\]

\begin{remark} 
\label{rem:size-prerad}
The collection $R\text{-}\mathrm{pr}$ of all preradicals on $R\text{-}\mathbf{Mod}$ need not be a set; see \cite{Fay1982,FernandezAlonso2011}. However, for every $R$-module $M$, the collection of its submodules $\operatorname{Sub}_R(M)$ is a set and forms a complete lattice. Thus, for any family $\mathscr S$ of preradicals under consideration, we require that
\[
\{\sigma(M):\sigma\in\mathscr S\}
\]
be a set for every $R$-module $M$. Meets and joins are then computed pointwise in $\operatorname{Sub}_R(M)$, without requiring $\mathscr S$ itself to be a set. The same convention applies to collections of additive  sub-bifunctors.
\end{remark}

\begin{definition}
\label{def:fully-invariant}
A submodule $N\leq M$ is fully invariant in $M$ if
\[
f(N)\subseteq N
\]
for every $f\in\operatorname{End}_R(M)$.
\end{definition}

By naturality, $\sigma(M)$ is fully invariant in $M$ for every $\sigma\in R\text{-}\mathrm{pr}$.

\begin{definition}
\label{def:idempotent-radical}
A preradical $\sigma$ is idempotent if $\sigma^2=\sigma$, and it is a radical if
\[
\sigma(M/\sigma(M))=0
\]
for every $R$-module $M$.
\end{definition}

These conditions are independent. The radical hull of a preradical $\sigma$, denoted by $\widehat{\sigma}$, is the least radical dominating $\sigma$ and is given by
\[
\widehat{\sigma}(M)
=
\bigcap_{\substack{N\leq M\\
                  \sigma(M/N)=0}}N.
\]
We refer to \cite{Raggi2004Operators} for the classical properties of this construction.

For an abelian group $G$ and a positive integer $m$, we write
\[
G[m]=\{x\in G:mx=0\},
\qquad
\sigma_m(G)=G[m].
\]
For a prime $p$, the $p$-primary torsion radical is given by
\[
t_p(G)=\bigcup_{n\geq1}G[p^n].
\]
The preradical $\sigma_p$ is idempotent but is not a radical, whereas the preradical $p(-)$, defined by $G\mapsto pG$, is a radical but is not idempotent. Moreover, $t_p$ is an idempotent radical and
\[
\widehat{\sigma_p}=t_p.
\]

\subsection{Extremal preradicals}
\label{sec:extremal-raggi}

Let $M$ be an $R$-module and let $N\leq M$. Following Raggi, R\'ios Montes, Rinc\'on, Fern\'andez-Alonso and Signoret \cite{Raggi2002}, we consider the preradicals
\[
\alpha_N^M(K)
=
\sum_{f\in\Hom_R(M,K)}f(N)
\]
and
\[
\omega_N^M(K)
=
\bigcap_{g\in\Hom_R(K,M)}g^{-1}(N).
\]
Both constructions are well defined for arbitrary submodules $N\leq M$, without requiring full invariance.

Their fundamental properties are summarized in the following result.

\begin{theorem}[Raggi et al.]
\label{thm:raggi-interval}
Let $N\leq M$ and let $\sigma\in R\text{-}\mathrm{pr}$. Then
\[
\alpha_N^M\leq\sigma
\quad\Longleftrightarrow\quad
N\leq\sigma(M),
\]
and
\[
\sigma\leq\omega_N^M
\quad\Longleftrightarrow\quad
\sigma(M)\leq N.
\]
Consequently,
\[
\sigma(M)=N
\quad\Longleftrightarrow\quad
\alpha_N^M\leq\sigma\leq\omega_N^M.
\]
\end{theorem}

The first two equivalences follow directly from naturality and the definitions of $\alpha_N^M$ and $\omega_N^M$. The resulting interval description is the classical Raggi interval criterion; see \cite[Proposition~5]{Raggi2002}.

\begin{corollary}
\label{cor:fully-invariant-raggi}
Let $N\leq M$. The following conditions are equivalent:
\begin{enumerate}
    \item $N$ is fully invariant in $M$;
    \item $N=\sigma(M)$ for some $\sigma\in R\text{-}\mathrm{pr}$;
    \item $\alpha_N^M(M)=N=\omega_N^M(M)$;
    \item $\alpha_N^M\leq\omega_N^M$.
\end{enumerate}
\end{corollary}

Whenever these conditions hold, the interval
\[
[\alpha_N^M,\omega_N^M]
\]
consists precisely of the preradicals taking the prescribed value $N$ at $M$. In particular, $\alpha_N^M$ and $\omega_N^M$ are respectively the least and the greatest preradicals realizing this value.

\section{Preradical-Induced Sub-Bifunctors and Galois Connections}
\label{sec:prerad-induced}

\subsection{Simultaneous Raggi Intervals}
\label{sec:sim-raggi}

Throughout this subsection, $R$ is an associative ring with identity and modules are unitary left $R$-modules. We apply Theorem~\ref{thm:raggi-interval} simultaneously to a family of prescribed values.

\begin{definition}[Family of prescribed values]
\label{def:prescribed-values}
A \textbf{family of prescribed values} is a collection
\[
\mathscr D=\{(M_i,N_i)\}_{i\in I},
\]
where $M_i$ is an $R$-module and $N_i\le M_i$ is a submodule, for each $i\in I$. The \textbf{class of realizations} of $\mathscr D$ is
\[
\operatorname{Real}(\mathscr D)
=
\left\{
\sigma\in R\text{-}\mathrm{pr}
:
\sigma(M_i)=N_i
\text{ for every }i\in I
\right\}.
\]
\end{definition}

\begin{definition}[Simultaneous extremal preradicals]
\label{def:simultaneous-extremal}
Let $\mathscr D=\{(M_i,N_i)\}_{i\in I}$ be a family of prescribed values. Define
\[
\alpha_{\mathscr D}
:=
\bigvee_{i\in I}\alpha_{N_i}^{M_i},
\qquad
\omega_{\mathscr D}
:=
\bigwedge_{i\in I}\omega_{N_i}^{M_i},
\]
where the join and meet are taken pointwise in the sense of Section~\ref{sec:prerad}. Explicitly, for every $R$-module $K$,
\[
\alpha_{\mathscr D}(K)
=
\sum_{i\in I}\ \sum_{f\in\Hom_R(M_i,K)} f(N_i)
\;\le\; K,
\]
and
\[
\omega_{\mathscr D}(K)
=
\bigcap_{i\in I}\ \bigcap_{g\in\Hom_R(K,M_i)} g^{-1}(N_i)
\;\le\; K.
\]
\end{definition}

\begin{theorem}[Simultaneous Raggi interval]
\label{thm:simultaneous-raggi}
Let $\mathscr D=\{(M_i,N_i)\}_{i\in I}$ be a family of prescribed values, and let $\sigma$ be a preradical on $R\text{-}\mathbf{Mod}$. Then
\[
\alpha_{\mathscr D}\le\sigma
\quad\Longleftrightarrow\quad
N_i\le\sigma(M_i)
\ \text{for every }i\in I,
\]
and
\[
\sigma\le\omega_{\mathscr D}
\quad\Longleftrightarrow\quad
\sigma(M_i)\le N_i
\ \text{for every }i\in I.
\]
Consequently,
\[
\operatorname{Real}(\mathscr D)
=
\{\sigma : \alpha_{\mathscr D}\le\sigma\le\omega_{\mathscr D}\},
\]
with the convention that this interval is empty whenever $\alpha_{\mathscr D}\not\le\omega_{\mathscr D}$.

Moreover, the following conditions are equivalent:
\begin{enumerate}
    \item[(a)] $\operatorname{Real}(\mathscr D)\ne\varnothing$;
    \item[(b)] $\alpha_{\mathscr D}\le\omega_{\mathscr D}$;
    \item[(c)] for all $i,j\in I$ and every $R$-morphism $f\colon M_i\to M_j$, one has
    \[
    f(N_i)\subseteq N_j;
    \]
    \item[(d)] $\alpha_{\mathscr D}(M_i)=N_i$ for every $i\in I$;
    \item[(e)] $\omega_{\mathscr D}(M_i)=N_i$ for every $i\in I$.
\end{enumerate}
\end{theorem}

\begin{proof}
We first apply the classical Raggi equivalences of Theorem~\ref{thm:raggi-interval} to each pair $(M_i,N_i)$. Since $\alpha_{\mathscr D}$ is the pointwise join of the preradicals $\alpha_{N_i}^{M_i}$, we have
\[
\alpha_{\mathscr D}\le\sigma
\quad\Longleftrightarrow\quad
\alpha_{N_i}^{M_i}\le\sigma
\ \text{for every }i\in I
\quad\Longleftrightarrow\quad
N_i\le\sigma(M_i)
\ \text{for every }i\in I.
\]
Similarly, since $\omega_{\mathscr D}$ is the pointwise meet of the preradicals $\omega_{N_i}^{M_i}$,
\[
\sigma\le\omega_{\mathscr D}
\quad\Longleftrightarrow\quad
\sigma\le\omega_{N_i}^{M_i}
\ \text{for every }i\in I
\quad\Longleftrightarrow\quad
\sigma(M_i)\le N_i
\ \text{for every }i\in I.
\]
Combining these two equivalences gives
\[
\sigma\in\operatorname{Real}(\mathscr D)
\Longleftrightarrow
\alpha_{\mathscr D}\le\sigma\le\omega_{\mathscr D},
\]
which is the stated interval description.

We now prove the chain of equivalences.

\emph{(a)$\Rightarrow$(c).} Suppose that $\sigma\in\operatorname{Real}(\mathscr D)$. Then $\sigma(M_i)=N_i$ for every $i\in I$. For an $R$-morphism $f\colon M_i\to M_j$, naturality of $\sigma$ gives
\[
f(N_i)=f\bigl(\sigma(M_i)\bigr)\subseteq\sigma(M_j)=N_j.
\]
Hence condition (c) holds.

\emph{(c)$\Rightarrow$(d).} Assume (c) and fix $j\in I$. By definition,
\[
\alpha_{\mathscr D}(M_j)
=
\sum_{i\in I}\ \sum_{f\colon M_i\to M_j} f(N_i).
\]
By (c), every summand $f(N_i)$ is contained in $N_j$, hence
\[
\alpha_{\mathscr D}(M_j)\subseteq N_j.
\]
Conversely, taking $i=j$ and $f=1_{M_j}$ in the defining sum yields
\[
N_j=1_{M_j}(N_j)\subseteq\alpha_{\mathscr D}(M_j).
\]
Therefore $\alpha_{\mathscr D}(M_j)=N_j$ for every $j\in I$, which is (d).

\emph{(d)$\Rightarrow$(a).} If (d) holds, then $\alpha_{\mathscr D}\in\operatorname{Real}(\mathscr D)$, so $\operatorname{Real}(\mathscr D)$ is nonempty.

\emph{(a)$\Leftrightarrow$(b).} This follows immediately from the interval description: $\operatorname{Real}(\mathscr D)$ is nonempty if and only if the interval $[\alpha_{\mathscr D},\omega_{\mathscr D}]$ is nonempty, which happens exactly when $\alpha_{\mathscr D}\le\omega_{\mathscr D}$.

\emph{(b)$\Rightarrow$(e).} Assume $\alpha_{\mathscr D}\le\omega_{\mathscr D}$. Then $\omega_{\mathscr D}$ belongs to the interval $[\alpha_{\mathscr D},\omega_{\mathscr D}]$. By the interval description, every preradical in this interval realizes $\mathscr D$, so in particular
\[
\omega_{\mathscr D}(M_i)=N_i
\qquad\text{for every }i\in I.
\]
Thus (e) holds.

\emph{(e)$\Rightarrow$(a).} If (e) holds, then $\omega_{\mathscr D}\in\operatorname{Real}(\mathscr D)$, so $\operatorname{Real}(\mathscr D)$ is nonempty.
\end{proof}

\begin{example} 
\label{ex:full-invariance-not-enough}
Let $R=\mathbb Z$ and let $p$ be a prime. Consider the family
\[
\mathscr D=\{(M_1,N_1),(M_2,N_2)\},
\]
where
\[
M_1=\mathbb Z/p\mathbb Z,
\qquad
N_1=M_1,
\qquad
M_2=\mathbb Z/p^2\mathbb Z,
\qquad
N_2=0.
\]
Each prescribed submodule is fully invariant in its ambient module: $N_1=M_1$ is trivially fully invariant, and $N_2=0$ is fully invariant in any module. However, consider the inclusion
\[
\iota\colon \mathbb Z/p\mathbb Z\longrightarrow \mathbb Z/p^2\mathbb Z,
\qquad
\iota(\bar 1)=\overline{p}.
\]
This is a well-defined $\mathbb Z$-morphism, since $p\cdot\overline{p}=\overline{p^2}=0$ in $\mathbb Z/p^2\mathbb Z$. On the prescribed submodule $N_1=M_1$, however,
\[
\iota(N_1)=\iota(\mathbb Z/p\mathbb Z)=\langle\overline{p}\rangle
\cong\mathbb Z/p\mathbb Z,
\]
which is not contained in $N_2=0$. Hence $\mathscr D$ is not compatible. By Theorem~\ref{thm:simultaneous-raggi}, $\operatorname{Real}(\mathscr D)$ is empty: there is no preradical $\sigma$ on $\mathbf{Ab}$ such that
\[
\sigma(\mathbb Z/p\mathbb Z)=\mathbb Z/p\mathbb Z
\qquad\text{and}\qquad
\sigma(\mathbb Z/p^2\mathbb Z)=0.
\]
This example shows that pointwise full invariance is not sufficient for simultaneous realization and prepares the compatibility theorem of the next subsection.
\end{example}

\subsection{Preradical-Induced Sub-Bifunctors}
\label{sec:prerad-induced-subfunctors}

Let $\mathcal A$ and $\mathcal B$ be additive categories, let $R$ be an associative ring with identity, and let
\[
\mathbb E\colon \mathcal A^{\mathrm{op}}\times\mathcal B\longrightarrow R\text{-}\mathbf{Mod}
\]
be a biadditive bifunctor. We denote by $\operatorname{Sub}(\mathbb E)$ the ordered class of biadditive sub-bifunctors of $\mathbb E$, ordered by pointwise inclusion and equipped with the pointwise operations.

For a preradical $\sigma$ on $R\text{-}\mathbf{Mod}$, define
\[
\mathbb E_\sigma:=\sigma\circ\mathbb E
\colon
\mathcal A^{\mathrm{op}}\times\mathcal B\longrightarrow R\text{-}\mathbf{Mod}
\]
on objects by
\[
\mathbb E_\sigma(C,A):=\sigma\bigl(\mathbb E(C,A)\bigr)\subseteq \mathbb E(C,A),
\]
and on morphisms by restriction. Naturality of $\sigma$ makes $\mathbb E_\sigma$ a sub-bifunctor of $\mathbb E$; additivity of $\sigma$, together with biadditivity of $\mathbb E$, makes it biadditive. Thus $\mathbb E_\sigma\in\operatorname{Sub}(\mathbb E)$. The evaluation map is
\[
\Phi_{\mathbb E}\colon
R\text{-}\mathrm{pr}
\longrightarrow
\operatorname{Sub}(\mathbb E),
\qquad
\sigma\longmapsto \mathbb E_\sigma.
\]
It is order-preserving. We denote its image by
\[
\operatorname{Ind}(\mathbb E):=\Phi_{\mathbb E}(R\text{-}\mathrm{pr})
\subseteq
\operatorname{Sub}(\mathbb E),
\]
the class of preradical-induced sub-bifunctors of $\mathbb E$. Corollary~\ref{cor:adjoint-consequences}(a) shows that evaluation preserves pointwise infima and suprema.

\begin{theorem}[Characterization of preradical-induced sub-bifunctors]
\label{thm:characterization}
Let $\mathbb F\subseteq\mathbb E$ be an additive sub-bifunctor. The following are equivalent:
\begin{enumerate}
    \item[(i)] $\mathbb F$ is induced by a preradical, i.e.\ $\mathbb F=\mathbb E_\sigma=\sigma\circ\mathbb E$ for some preradical $\sigma$ on $R\text{-}\mathbf{Mod}$;
    \item[(ii)] for every pair of objects $(C,A)$, the submodule $\mathbb F(C,A)$ is fully invariant in $\mathbb E(C,A)$;
    \item[(iii)] for every $R$-morphism $u\colon \mathbb E(C,A)\to\mathbb E(D,B)$, one has
    \[
    u\bigl(\mathbb F(C,A)\bigr)\subseteq \mathbb F(D,B).
    \]
\end{enumerate}
\end{theorem}

\begin{proof}
\emph{(i)$\Rightarrow$(iii).} Suppose that $\mathbb F=\mathbb E_\sigma$ for some preradical $\sigma$. Let $u\colon \mathbb E(C,A)\to\mathbb E(D,B)$ be an $R$-morphism. By naturality of $\sigma$,
\[
u\bigl(\mathbb F(C,A)\bigr)
=
u\bigl(\sigma(\mathbb E(C,A))\bigr)
\subseteq
\sigma(\mathbb E(D,B))
=
\mathbb F(D,B).
\]
Hence (iii) holds.

\emph{(iii)$\Rightarrow$(ii).} Assume (iii). Taking $(D,B)=(C,A)$ and $u\in\operatorname{End}_R(\mathbb E(C,A))$, we obtain
\[
u\bigl(\mathbb F(C,A)\bigr)\subseteq \mathbb F(C,A)
\]
for every endomorphism $u$ of $\mathbb E(C,A)$. Thus $\mathbb F(C,A)$ is fully invariant in $\mathbb E(C,A)$.

\emph{(ii)$\Rightarrow$(iii).} Assume (ii). Let $u\colon \mathbb E(C,A)\to\mathbb E(D,B)$ be an $R$-morphism. Consider
\[
T:=\mathbb E(C\oplus D,\,A\oplus B).
\]
By biadditivity of $\mathbb E$, there is a canonical decomposition
\[
T\cong
\mathbb E(C,A)\oplus \mathbb E(C,B)\oplus \mathbb E(D,A)\oplus \mathbb E(D,B).
\]
Since $\mathbb F$ is an additive sub-bifunctor, its value at $(C\oplus D,A\oplus B)$ decomposes compatibly:
\[
\mathbb F(C\oplus D,A\oplus B)
\cong
\mathbb F(C,A)\oplus \mathbb F(C,B)\oplus \mathbb F(D,A)\oplus \mathbb F(D,B).
\]
Let
\[
\pi_{C,A}\colon T\longrightarrow \mathbb E(C,A)
\]
be the projection onto the first summand, and let
\[
\iota_{D,B}\colon \mathbb E(D,B)\longrightarrow T
\]
be the inclusion of the fourth summand. Define the endomorphism
\[
\widetilde u:=\iota_{D,B}\circ u\circ \pi_{C,A}
\in
\operatorname{End}_R(T).
\]
By (ii), $\mathbb F(C\oplus D,A\oplus B)$ is fully invariant in $T$, hence
\[
\widetilde u\bigl(\mathbb F(C\oplus D,A\oplus B)\bigr)
\subseteq
\mathbb F(C\oplus D,A\oplus B).
\]
Now let $x\in \mathbb F(C,A)$. Viewed as an element of the first summand of $\mathbb F(C\oplus D,A\oplus B)$, we have
\[
\widetilde u(x)=\iota_{D,B}(u(x)).
\]
Since $\widetilde u(x)\in \mathbb F(C\oplus D,A\oplus B)$, projecting to the fourth summand gives
\[
u(x)\in \mathbb F(D,B).
\]
As $x\in \mathbb F(C,A)$ was arbitrary, $u(\mathbb F(C,A))\subseteq \mathbb F(D,B)$. This proves (iii).

\emph{(iii)$\Rightarrow$(i).} Assume (iii). Consider the family of prescribed values
\[
\mathscr D_{\mathbb F}
=
\bigl\{(\mathbb E(C,A),\mathbb F(C,A))\bigr\}_{(C,A)\in\mathcal A^{\mathrm{op}}\times\mathcal B}.
\]
Condition (iii) is precisely the compatibility condition of Theorem~\ref{thm:simultaneous-raggi}: for every pair of indices $(C,A)$ and $(D,B)$ and every $R$-morphism $u\colon \mathbb E(C,A)\to\mathbb E(D,B)$, one has $u(\mathbb F(C,A))\subseteq \mathbb F(D,B)$. Therefore, by the simultaneous Raggi interval theorem, the family $\mathscr D_{\mathbb F}$ admits a realization: there exists a preradical $\sigma$ on $R\text{-}\mathbf{Mod}$ such that
\[
\sigma\bigl(\mathbb E(C,A)\bigr)=\mathbb F(C,A)
\qquad
\text{for every }(C,A).
\]
Equivalently, $\mathbb F=\sigma\circ\mathbb E=\mathbb E_\sigma$. Hence (i) holds.
\end{proof}

\begin{remark}
The passage from (ii) to (iii) is where biadditivity is essential. Pointwise full invariance only controls endomorphisms of each individual value $\mathbb E(C,A)$. The biproduct decomposition of $\mathbb E(C\oplus D,A\oplus B)$ allows an arbitrary $R$-morphism $u\colon \mathbb E(C,A)\to\mathbb E(D,B)$ to be encoded as an endomorphism of a single value of $\mathbb E$, to which full invariance can then be applied. In this way, biadditivity converts pointwise full invariance into compatibility between different values of the bifunctor.
\end{remark}

\subsection{The Adjoint Triple}
\label{sec:adjoint-triple}

We work under the set-theoretic conventions of Remark~\ref{rem:size-prerad}. For every additive sub-bifunctor $\mathbb F\in\operatorname{Sub}(\mathbb E)$, define
\[
\alpha_{\mathbb E}(\mathbb F)
=
\bigvee_{(C,A)\in\mathcal A^{\mathrm{op}}\times\mathcal B}
\alpha_{\mathbb F(C,A)}^{\mathbb E(C,A)},
\qquad
\omega_{\mathbb E}(\mathbb F)
=
\bigwedge_{(C,A)\in\mathcal A^{\mathrm{op}}\times\mathcal B}
\omega_{\mathbb F(C,A)}^{\mathbb E(C,A)}.
\]
These assignments are order-preserving and yield preradicals on $R\text{-}\mathbf{Mod}$ by the constructions of Definition~\ref{def:simultaneous-extremal}.

\begin{theorem}[The adjoint triple]
\label{thm:adjoint-triple}
For every $\mathbb F\in\operatorname{Sub}(\mathbb E)$ and every $\sigma\in R\text{-}\mathrm{pr}$,
\[
\alpha_{\mathbb E}(\mathbb F)\le\sigma
\quad\Longleftrightarrow\quad
\mathbb F\subseteq\Phi_{\mathbb E}(\sigma),
\]
and
\[
\Phi_{\mathbb E}(\sigma)\subseteq\mathbb F
\quad\Longleftrightarrow\quad
\sigma\le\omega_{\mathbb E}(\mathbb F).
\]
Consequently,
\[
\alpha_{\mathbb E}\dashv\Phi_{\mathbb E}\dashv\omega_{\mathbb E}.
\]
\end{theorem}

\begin{proof}
Apply the universal properties of the simultaneous extremal preradicals (Theorem~\ref{thm:simultaneous-raggi}) to the family
\[
\mathscr D_{\mathbb F}
=
\bigl\{(\mathbb E(C,A),\mathbb F(C,A))\bigr\}_{(C,A)\in\mathcal A^{\mathrm{op}}\times\mathcal B}.
\]
The first equivalence of that proposition gives
\[
\alpha_{\mathscr D_{\mathbb F}}\le\sigma
\quad\Longleftrightarrow\quad
\mathbb F(C,A)\subseteq\sigma(\mathbb E(C,A))
\ \text{for every }(C,A),
\]
which is precisely $\mathbb F\subseteq\Phi_{\mathbb E}(\sigma)$. The second equivalence gives
\[
\sigma\le\omega_{\mathscr D_{\mathbb F}}
\quad\Longleftrightarrow\quad
\sigma(\mathbb E(C,A))\subseteq\mathbb F(C,A)
\ \text{for every }(C,A),
\]
which is precisely $\Phi_{\mathbb E}(\sigma)\subseteq\mathbb F$. Since $\alpha_{\mathbb E}(\mathbb F)=\alpha_{\mathscr D_{\mathbb F}}$ and $\omega_{\mathbb E}(\mathbb F)=\omega_{\mathscr D_{\mathbb F}}$, the two stated equivalences follow.
\end{proof}

\begin{corollary}
\label{cor:adjoint-consequences}
The following assertions hold.
\begin{enumerate}
    \item[(a)] The evaluation map $\Phi_{\mathbb E}$ preserves pointwise infima and suprema of admissible families; equivalently, it preserves both operations directly by pointwise evaluation. Consequently, $\operatorname{Ind}(\mathbb E)$ is closed under both operations in $\operatorname{Sub}(\mathbb E)$.
    \item[(b)] For an induced sub-bifunctor $\mathbb F\in\operatorname{Ind}(\mathbb E)$, the fiber of $\Phi_{\mathbb E}$ over $\mathbb F$ is the simultaneous Raggi interval
    \[
    \Phi_{\mathbb E}^{-1}(\mathbb F)
    =
    [\alpha_{\mathbb E}(\mathbb F),\,\omega_{\mathbb E}(\mathbb F)].
    \]
    Its endpoints realize $\mathbb F$; that is,
    \[
    \Phi_{\mathbb E}\bigl(\alpha_{\mathbb E}(\mathbb F)\bigr)=\mathbb F
    \qquad\text{and}\qquad
    \Phi_{\mathbb E}\bigl(\omega_{\mathbb E}(\mathbb F)\bigr)=\mathbb F.
    \]
    Moreover, $\alpha_{\mathbb E}(\mathbb F)$ and $\omega_{\mathbb E}(\mathbb F)$ are respectively the least and the greatest preradicals inducing $\mathbb F$.
    \item[(c)] If $\mathbb F\in\operatorname{Sub}(\mathbb E)$ is not induced, then the fiber $\Phi_{\mathbb E}^{-1}(\mathbb F)$ is empty and $\alpha_{\mathbb E}(\mathbb F)\not\le\omega_{\mathbb E}(\mathbb F)$.
\end{enumerate}
\end{corollary}

\begin{proof}
Part (a) is a consequence of the triple adjunction: the right adjoint $\Phi_{\mathbb E}$ preserves infima, and the left adjoint $\Phi_{\mathbb E}$ preserves suprema. Alternatively, both statements follow directly from the pointwise definition of $\Phi_{\mathbb E}$ and the fact that pointwise joins and meets of preradicals are computed inside the submodule lattices of the fixed modules $\mathbb E(C,A)$. The closure of $\operatorname{Ind}(\mathbb E)$ under both operations is then immediate from the preservation properties.

For part (b), let $\mathbb F$ be induced. By Theorem~\ref{thm:characterization}, the family $\mathscr D_{\mathbb F}$ is compatible, so Theorem~\ref{thm:simultaneous-raggi} applies. That theorem identifies the class of realizations of $\mathscr D_{\mathbb F}$ with the interval $[\alpha_{\mathbb E}(\mathbb F),\omega_{\mathbb E}(\mathbb F)]$ and shows that both endpoints realize $\mathscr D_{\mathbb F}$. Since the realizations of $\mathscr D_{\mathbb F}$ are precisely the preradicals $\sigma$ with $\Phi_{\mathbb E}(\sigma)=\mathbb F$, the stated description of the fiber follows. The minimality and maximality of the endpoints are part of the interval description.

For part (c), if $\mathbb F$ is not induced, then the family $\mathscr D_{\mathbb F}$ is not compatible by Theorem~\ref{thm:characterization}. By Theorem~\ref{thm:simultaneous-raggi}, the realization class is empty and $\alpha_{\mathbb E}(\mathbb F)\not\le\omega_{\mathbb E}(\mathbb F)$. Equivalently, the fiber of $\Phi_{\mathbb E}$ over $\mathbb F$ is empty.
\end{proof}

\begin{remark}
The adjunction above is analogous in spirit to, but distinct from, the Galois connections between lattices of preradicals studied by Fernández-Alonso and Magaña \cite{FernandezAlonsoMagana2016,FernandezAlonsoMagana2020}. Those works consider Galois connections induced by adjoint pairs between module categories and by ring epimorphisms. By contrast, the adjunction $\alpha_{\mathbb E}\dashv\Phi_{\mathbb E}\dashv\omega_{\mathbb E}$ arises from evaluating preradicals on the values of a fixed biadditive bifunctor $\mathbb E$, and its extremal maps are built from the Raggi constructions applied simultaneously to the family of marked values $(\mathbb E(C,A),\mathbb F(C,A))$. We make no claim of absolute bibliographic priority; the purpose here is to isolate the bifunctorial evaluation setting and its consequences for induced sub-bifunctors.
\end{remark}

\subsection{Approximation and Lattice Congruences}
\label{sec:approximations-congruences}

We collect the consequences of the adjunctions $\alpha_{\mathbb E}\dashv\Phi_{\mathbb E}\dashv\omega_{\mathbb E}$ in two propositions, one acting on sub-bifunctors and one acting on preradicals. Throughout, we use the set-theoretic conventions of Remark~\ref{rem:size-prerad} and the fiber description of Corollary~\ref{cor:adjoint-consequences}.

\begin{proposition}[Approximation operators on sub-bifunctors]
\label{prop:induced-approximations}
Define endomorphisms of $\operatorname{Sub}(\mathbb E)$ by
\[
U_{\mathbb E}:=\Phi_{\mathbb E}\circ\alpha_{\mathbb E},
\qquad
L_{\mathbb E}:=\Phi_{\mathbb E}\circ\omega_{\mathbb E}.
\]
Then the following assertions hold.
\begin{enumerate}
    \item[(i)] $U_{\mathbb E}$ is a closure operator and $L_{\mathbb E}$ is an interior operator on $\operatorname{Sub}(\mathbb E)$.
    \item[(ii)] For every $\mathbb F\in\operatorname{Sub}(\mathbb E)$,
    \[
    L_{\mathbb E}(\mathbb F)\subseteq\mathbb F\subseteq U_{\mathbb E}(\mathbb F).
    \]
    \item[(iii)] $L_{\mathbb E}(\mathbb F)$ is the greatest preradical-induced sub-bifunctor contained in $\mathbb F$, and $U_{\mathbb E}(\mathbb F)$ is the least preradical-induced sub-bifunctor containing $\mathbb F$.
    \item[(iv)] The fixed points of both operators coincide with the induced sub-bifunctors:
    \[
    \operatorname{Fix}(U_{\mathbb E})
    =
    \operatorname{Fix}(L_{\mathbb E})
    =
    \operatorname{Ind}(\mathbb E).
    \]
    \item[(v)] The absorption identities hold:
    \[
    U_{\mathbb E}L_{\mathbb E}=L_{\mathbb E},
    \qquad
    L_{\mathbb E}U_{\mathbb E}=U_{\mathbb E}.
    \]
\end{enumerate}
\end{proposition}

\begin{proof}
The monotonicity of $U_{\mathbb E}$ and $L_{\mathbb E}$ follows from the monotonicity of $\alpha_{\mathbb E}$, $\Phi_{\mathbb E}$, and $\omega_{\mathbb E}$. The inclusions in (ii) are the unit and counit inequalities of the adjunctions in Theorem~\ref{thm:adjoint-triple}:
\[
\mathbb F\subseteq\Phi_{\mathbb E}\alpha_{\mathbb E}(\mathbb F)=U_{\mathbb E}(\mathbb F),
\qquad
L_{\mathbb E}(\mathbb F)=\Phi_{\mathbb E}\omega_{\mathbb E}(\mathbb F)\subseteq\mathbb F.
\]
For (iii), suppose that $\mathbb H=\Phi_{\mathbb E}(\tau)$ is induced and $\mathbb F\subseteq\mathbb H$. By the first adjunction of Theorem~\ref{thm:adjoint-triple}, $\alpha_{\mathbb E}(\mathbb F)\le\tau$, hence
\[
U_{\mathbb E}(\mathbb F)
=
\Phi_{\mathbb E}\alpha_{\mathbb E}(\mathbb F)
\subseteq
\Phi_{\mathbb E}(\tau)
=
\mathbb H.
\]
Thus $U_{\mathbb E}(\mathbb F)$ is the least induced sub-bifunctor containing $\mathbb F$. The dual argument with the second adjunction gives (iii) for $L_{\mathbb E}$. Idempotence and the absorption identities follow from the triangle identities of the adjunctions and from the fact that $U_{\mathbb E}(\mathbb F)$ and $L_{\mathbb E}(\mathbb F)$ are induced. This proves (i), (iv), and (v).
\end{proof}

\begin{proposition}[Interior and closure operators on preradicals]
\label{prop:extremal-representatives}
Define endomorphisms of $R\text{-}\mathrm{pr}$ by
\[
i_{\mathbb E}:=\alpha_{\mathbb E}\circ\Phi_{\mathbb E},
\qquad
k_{\mathbb E}:=\omega_{\mathbb E}\circ\Phi_{\mathbb E}.
\]
Then the following assertions hold.
\begin{enumerate}
    \item[(i)] $i_{\mathbb E}$ is an interior operator and $k_{\mathbb E}$ is a closure operator on $R\text{-}\mathrm{pr}$.
    \item[(ii)] For every preradical $\sigma$,
    \[
    i_{\mathbb E}(\sigma)\le\sigma\le k_{\mathbb E}(\sigma),
    \qquad
    \Phi_{\mathbb E}\bigl(i_{\mathbb E}(\sigma)\bigr)
    =
    \Phi_{\mathbb E}(\sigma)
    =
    \Phi_{\mathbb E}\bigl(k_{\mathbb E}(\sigma)\bigr).
    \]
    \item[(iii)] The absorption identities hold:
    \[
    i_{\mathbb E}k_{\mathbb E}=i_{\mathbb E},
    \qquad
    k_{\mathbb E}i_{\mathbb E}=k_{\mathbb E}.
    \]
    \item[(iv)] For every $\sigma$, the preradicals $i_{\mathbb E}(\sigma)$ and $k_{\mathbb E}(\sigma)$ are respectively the least and the greatest preradicals inducing the same sub-bifunctor as $\sigma$.
\end{enumerate}
\end{proposition}

\begin{proof}
The inequalities in (ii) are the counit and unit inequalities of the adjunctions in Theorem~\ref{thm:adjoint-triple}. Since $\mathbb F=\Phi_{\mathbb E}(\sigma)$ is induced, Corollary~\ref{cor:adjoint-consequences}(b) identifies the fiber $\Phi_{\mathbb E}^{-1}(\mathbb F)$ with the interval $[\alpha_{\mathbb E}(\mathbb F),\omega_{\mathbb E}(\mathbb F)]$. Both endpoints belong to this fiber, which yields the equalities in (ii) and the extremal description in (iv). Idempotence and the absorption identities follow from the triangle identities, as in Proposition~\ref{prop:induced-approximations}. Monotonicity is inherited from the three maps involved. This proves (i) and (iii).
\end{proof}

We now introduce the equivalence relation determined by evaluation on $\mathbb E$. For preradicals $\sigma,\tau\in R\text{-}\mathrm{pr}$, set
\[
\sigma\sim_{\mathbb E}\tau
\quad\Longleftrightarrow\quad
\Phi_{\mathbb E}(\sigma)=\Phi_{\mathbb E}(\tau).
\]
This is an equivalence relation. By Proposition~\ref{prop:extremal-representatives}(iv), the equivalence class of $\sigma$ is the simultaneous Raggi interval
\[
[\sigma]_{\sim_{\mathbb E}}
=
\bigl[i_{\mathbb E}(\sigma),\,k_{\mathbb E}(\sigma)\bigr].
\]

\begin{theorem}[Lattice congruence and quotient]
\label{thm:induced-lattice-quotient}
The relation $\sim_{\mathbb E}$ is a lattice congruence on the large partially ordered class $R\text{-}\mathrm{pr}$. Explicitly, if $(\sigma_j)_{j\in J}$ and $(\tau_j)_{j\in J}$ are admissible families with $\sigma_j\sim_{\mathbb E}\tau_j$ for every $j\in J$, then
\[
\bigvee_{j\in J}\sigma_j
\sim_{\mathbb E}
\bigvee_{j\in J}\tau_j,
\qquad
\bigwedge_{j\in J}\sigma_j
\sim_{\mathbb E}
\bigwedge_{j\in J}\tau_j.
\]
The induced order on the quotient is characterized by
\[
[\sigma]\le[\tau]
\quad\Longleftrightarrow\quad
\Phi_{\mathbb E}(\sigma)\subseteq\Phi_{\mathbb E}(\tau).
\]
The ordered quotient is canonically identified with $\operatorname{Ind}(\mathbb E)$ via $[\sigma]\mapsto\Phi_{\mathbb E}(\sigma)$. To avoid forming a collection of proper classes, one may use as a model either the ordered class of minimal representatives
\[
\operatorname{Fix}(i_{\mathbb E})
=
\{i_{\mathbb E}(\sigma):\sigma\in R\text{-}\mathrm{pr}\},
\]
or the ordered class of maximal representatives
\[
\operatorname{Fix}(k_{\mathbb E})
=
\{k_{\mathbb E}(\sigma):\sigma\in R\text{-}\mathrm{pr}\}.
\]
Both are isomorphic to $\operatorname{Ind}(\mathbb E)$ as partially ordered classes. The lattice operations of the quotient are transported by these identifications; we do not assert that the collections of chosen representatives are closed under both ambient pointwise operations of $R\text{-}\mathrm{pr}$.
\end{theorem}

\begin{proof}
Since $\Phi_{\mathbb E}$ preserves pointwise joins and meets (Corollary~\ref{cor:adjoint-consequences}(a)), the relation $\sim_{\mathbb E}$ is compatible with these operations, which proves the congruence property. The description of the order on the quotient follows from the fact that $\Phi_{\mathbb E}$ is order-preserving and that $[\sigma]\le[\tau]$ holds exactly when $\Phi_{\mathbb E}(\sigma)\subseteq\Phi_{\mathbb E}(\tau)$. The identification with $\operatorname{Ind}(\mathbb E)$ is then immediate. The description of the fibers as intervals and the identification of the minimal and maximal representatives are given by Proposition~\ref{prop:extremal-representatives}.
\end{proof}

\begin{corollary}[Injectivity and singleton fibers]
\label{cor:absorption-identities}
The following conditions are equivalent:
\begin{enumerate}
    \item[(a)] $\Phi_{\mathbb E}$ is injective;
    \item[(b)] $i_{\mathbb E}=k_{\mathbb E}$;
    \item[(c)] $i_{\mathbb E}$ and $k_{\mathbb E}$ commute;
    \item[(d)] every nonempty fiber of $\Phi_{\mathbb E}$ is a singleton.
\end{enumerate}
\end{corollary}

\begin{proof}
The equivalence (a)$\Leftrightarrow$(d) is immediate from the definition of injectivity. By Proposition~\ref{prop:extremal-representatives}, the fiber over an induced sub-bifunctor $\mathbb F$ is the interval $[i_{\mathbb E}(\sigma),k_{\mathbb E}(\sigma)]$ for any $\sigma$ with $\Phi_{\mathbb E}(\sigma)=\mathbb F$. This interval is a singleton exactly when $i_{\mathbb E}(\sigma)=k_{\mathbb E}(\sigma)$. Hence (a)$\Leftrightarrow$(b). The equivalence (b)$\Leftrightarrow$(c) follows from the absorption identities $i_{\mathbb E}k_{\mathbb E}=i_{\mathbb E}$ and $k_{\mathbb E}i_{\mathbb E}=k_{\mathbb E}$: if the two operators commute, then $i_{\mathbb E}=k_{\mathbb E}$; conversely, if they coincide, they commute trivially.
\end{proof}

\subsection{The Ext-Spectrum}
\label{sec:ext-spectrum}

Let $(\mathcal C,\mathbb E,\mathfrak s)$ be an extriangulated category. We specialize the preceding constructions to its extension bifunctor. We work under the set-theoretic conventions of Remark~\ref{rem:size-prerad} and speak of isomorphism types or use a formal notation; we do not assume that every isomorphism class is a set.

\begin{definition}[Unmarked and marked Ext-spectra]
\label{def:ext-spectra}
The \textbf{unmarked Ext-spectrum} of $\mathcal C$ is the collection of isomorphism types of the groups appearing as values of $\mathbb E$:
\[
\operatorname{Spec}_{\mathrm{Ext}}(\mathcal C)
:=
\bigl\{
[\mathbb E(C,A)]
:
C,A\in\mathcal C
\bigr\}.
\]
For an additive sub-bifunctor $\mathbb F\subseteq\mathbb E$, the \textbf{marked Ext-spectrum} of the pair $(\mathcal C,\mathbb F)$ is the collection of isomorphism types of pairs
\[
\operatorname{Spec}_{\mathrm{Ext}}(\mathcal C,\mathbb F)
:=
\bigl\{
[(\mathbb E(C,A),\mathbb F(C,A))]
:
C,A\in\mathcal C
\bigr\}.
\]
Two pairs $(G,H)$ and $(G',H')$ of abelian groups with $H\le G$ and $H'\le G'$ are \textbf{isomorphic} if there exists an isomorphism $u\colon G\to G'$ such that $u(H)=H'$. Thus an isomorphism of marked pairs carries the distinguished subgroup to the distinguished subgroup.
\end{definition}

The unmarked spectrum retains only the isomorphism types of the extension groups, whereas the marked spectrum retains the types of the pairs consisting of an extension group and the corresponding value of $\mathbb F$. Neither spectrum preserves the full object-indexing or the bifunctorial morphisms.

\begin{proposition}[The unmarked spectrum and Ext-equivalence]
\label{prop:unmarked-congruence}
Define $\sigma\sim_{\mathbb E}\tau$ for preradicals $\sigma,\tau$ on $\mathbf{Ab}$ by
\[
\sigma\sim_{\mathbb E}\tau
\quad\Longleftrightarrow\quad
\sigma\circ\mathbb E=\tau\circ\mathbb E.
\]
Then $\sigma\sim_{\mathbb E}\tau$ if and only if $\sigma(G)=\tau(G)$ for every abelian group $G$ occurring as a value of $\mathbb E$. Consequently, the congruence $\sim_{\mathbb E}$ is determined by the unmarked Ext-spectrum. It depends only on the isomorphism types of the values of $\mathbb E$, not on the morphisms of the bifunctor.
\end{proposition}

\begin{proof}
The condition $\sigma\circ\mathbb E=\tau\circ\mathbb E$ means $\sigma(\mathbb E(C,A))=\tau(\mathbb E(C,A))$ for all objects $C,A$. Hence it is necessary that $\sigma$ and $\tau$ agree on all groups in the unmarked spectrum. Conversely, suppose that $\sigma(G)=\tau(G)$ for every group $G$ in the unmarked spectrum. If $G=\mathbb E(C,A)$ and $G'\cong G$ via an isomorphism $u\colon G\to G'$, naturality of preradicals gives
\[
u(\sigma(G))=\sigma(G')
\qquad\text{and}\qquad
u(\tau(G))=\tau(G').
\]
Since $\sigma(G)=\tau(G)$, we obtain $\sigma(G')=\tau(G')$. Thus agreement on the chosen representatives implies agreement on every value of $\mathbb E$, and therefore $\sigma\sim_{\mathbb E}\tau$.
\end{proof}

\begin{remark}
Proposition~\ref{prop:unmarked-congruence} does not assert that the unmarked spectrum determines the closed sub-bifunctors, the relative extriangulated structures, or the extriangulated hull. It only determines the congruence of preradicals by evaluation on the values of $\mathbb E$.
\end{remark}

\begin{proposition}[The marked spectrum determines the realization interval]
\label{prop:marked-extremals}
For an additive sub-bifunctor $\mathbb F\subseteq\mathbb E$, the extremal preradicals
\[
\alpha_{\mathbb E}(\mathbb F)
=
\bigvee_{(C,A)}
\alpha_{\mathbb F(C,A)}^{\mathbb E(C,A)},
\qquad
\omega_{\mathbb E}(\mathbb F)
=
\bigwedge_{(C,A)}
\omega_{\mathbb F(C,A)}^{\mathbb E(C,A)}
\]
depend only on the marked Ext-spectrum of $(\mathcal C,\mathbb F)$. Consequently, the realization interval
\[
\Phi_{\mathbb E}^{-1}(\mathbb F)
=
[\alpha_{\mathbb E}(\mathbb F),\omega_{\mathbb E}(\mathbb F)]
\]
is also determined by the marked spectrum. This interval may be empty.
\end{proposition}

\begin{proof}
Suppose that $(G,H)$ and $(G',H')$ are isomorphic marked pairs, with isomorphism $u\colon G\to G'$ satisfying $u(H)=H'$. For any abelian group $K$,
\[
\alpha_H^G(K)
=
\sum_{f\colon G\to K} f(H).
\]
As $f$ ranges over all morphisms $G\to K$, the composition $f\circ u^{-1}$ ranges over all morphisms $G'\to K$, and
\[
(f\circ u^{-1})(H')=f\bigl(u^{-1}(H')\bigr)=f(H).
\]
Hence the set of subgroups of $K$ appearing in the sum is unchanged, so $\alpha_H^G(K)=\alpha_{H'}^{G'}(K)$. Dually, as $g$ ranges over $\Hom(K,G)$, the composition $u\circ g$ ranges over $\Hom(K,G')$, and
\[
(u\circ g)^{-1}(H')=g^{-1}(u^{-1}(H'))=g^{-1}(H).
\]
Therefore $\omega_H^G(K)=\omega_{H'}^{G'}(K)$. Thus replacing each marked value by an isomorphic marked value leaves all extremal preradicals unchanged. The interval is then determined by Theorem~\ref{thm:simultaneous-raggi}.
\end{proof}

\begin{remark}
Realizing the marked spectrum means realizing the prescriptions attached to \emph{all} its marked pairs simultaneously, not selecting an arbitrary value for each isomorphism type of group. The interval description of Proposition~\ref{prop:marked-extremals} refers to the whole family $\{(\mathbb E(C,A),\mathbb F(C,A))\}_{(C,A)}$.
\end{remark}

\begin{corollary}[Isospectral induced sub-bifunctors]
\label{cor:isospectral-induced}
Let $\mathbb F,\mathbb F'\subseteq\mathbb E$ be additive sub-bifunctors with the same marked Ext-spectrum. If at least one of $\mathbb F$ and $\mathbb F'$ is preradical-induced, then both are preradical-induced and $\mathbb F=\mathbb F'$. This statement does not require $\mathbb F$ or $\mathbb F'$ to be closed.
\end{corollary}

\begin{proof}
By Proposition~\ref{prop:marked-extremals}, the two sub-bifunctors have the same extremal preradicals and hence the same realization interval. If $\mathbb F$ is induced, its realization interval is nonempty. Therefore the common interval is nonempty, so $\mathbb F'$ is also induced. Choose a preradical $\sigma$ in this common interval. Then
\[
\mathbb F=\sigma\circ\mathbb E=\mathbb F'.
\]
\end{proof}

We now record a comparison and reduction result for spectra. For a collection of abelian groups $\mathscr G$, let $\operatorname{add}(\mathscr G)$ denote its closure under isomorphisms, direct summands, and arbitrary direct sums.

\begin{proposition}[Reduction to additive closures]
\label{prop:reduction-additive}
Let $\mathscr G$ be a collection of abelian groups. If two preradicals $\sigma,\tau$ on $\mathbf{Ab}$ satisfy $\sigma(G)=\tau(G)$ for every $G\in\mathscr G$, then they satisfy $\sigma(H)=\tau(H)$ for every $H\in\operatorname{add}(\mathscr G)$.
\end{proposition}

\begin{proof}
Agreement is invariant under isomorphisms by naturality. It extends to direct summands by the retract argument: if $H$ is a direct summand of $G\in\mathscr G$, with inclusion $j\colon H\to G$ and projection $q\colon G\to H$ satisfying $qj=1_H$, then naturality gives
\[
\sigma(H)=qj(\sigma(H))\subseteq q(\sigma(G))=q(\tau(G))\subseteq\tau(H),
\]
and the reverse inclusion follows by exchanging $\sigma$ and $\tau$.

For arbitrary direct sums, let $(G_i)_{i\in I}\subseteq\mathscr G$. For each $i$, the inclusion $\iota_i\colon G_i\to\bigoplus_i G_i$ gives
\[
\iota_i(\sigma(G_i))=\iota_i(\tau(G_i))\subseteq \tau\Bigl(\bigoplus_i G_i\Bigr),
\]
so $\bigoplus_i\sigma(G_i)\subseteq\tau(\bigoplus_i G_i)$. Conversely, if $x\in\sigma(\bigoplus_i G_i)$, then $x$ has finite support. For each coordinate projection $\pi_i\colon\bigoplus_i G_i\to G_i$, naturality gives $\pi_i(x)\in\sigma(G_i)=\tau(G_i)$. Since only finitely many coordinates are nonzero,
\[
x=\sum_i \iota_i\pi_i(x)\in\bigoplus_i\tau(G_i)\subseteq\tau\Bigl(\bigoplus_i G_i\Bigr).
\]
Hence $\sigma(\bigoplus_i G_i)=\bigoplus_i\sigma(G_i)=\bigoplus_i\tau(G_i)=\tau(\bigoplus_i G_i)$. Thus agreement extends to $\operatorname{add}(\mathscr G)$.
\end{proof}

\begin{remark}
No analogous statement is asserted for arbitrary products. In general, a preradical only satisfies
\[
\sigma\Bigl(\prod_i G_i\Bigr)\subseteq\prod_i\sigma(G_i),
\]
and equality may fail.
\end{remark}

\begin{corollary}[Comparison of Ext-spectra]
\label{cor:comparison-spectra}
Let $(\mathcal C,\mathbb E_{\mathcal C},\mathfrak s_{\mathcal C})$ and $(\mathcal D,\mathbb E_{\mathcal D},\mathfrak s_{\mathcal D})$ be extriangulated categories. Suppose that every extension group of $\mathcal C$ belongs to the additive closure of the extension groups of $\mathcal D$. Then
\[
\sim_{\mathbb E_{\mathcal D}}
\subseteq
\sim_{\mathbb E_{\mathcal C}}.
\]
Consequently, there is a well-defined surjective map of ordered classes
\[
\operatorname{Ind}(\mathbb E_{\mathcal D})
\longrightarrow
\operatorname{Ind}(\mathbb E_{\mathcal C}),
\qquad
\Phi_{\mathbb E_{\mathcal D}}(\sigma)
\longmapsto
\Phi_{\mathbb E_{\mathcal C}}(\sigma).
\]
This map preserves the pointwise operations induced by evaluation. If the hypothesis holds in both directions, then the two congruences coincide and the map is an isomorphism of ordered classes.
\end{corollary}

\begin{proof}
If $\sigma\sim_{\mathbb E_{\mathcal D}}\tau$, then $\sigma$ and $\tau$ agree on all values of $\mathbb E_{\mathcal D}$. By Proposition~\ref{prop:reduction-additive}, they agree on the additive closure of these values, hence on all values of $\mathbb E_{\mathcal C}$. Therefore $\sigma\sim_{\mathbb E_{\mathcal C}}\tau$, proving the inclusion of congruences.

The map on induced sub-bifunctors is well defined by this inclusion. It is surjective because every induced sub-bifunctor of $\mathbb E_{\mathcal C}$ has the form $\Phi_{\mathbb E_{\mathcal C}}(\sigma)$ for some preradical $\sigma$, and the same $\sigma$ defines an element of $\operatorname{Ind}(\mathbb E_{\mathcal D})$. It preserves the pointwise operations because the evaluation maps $\Phi_{\mathbb E_{\mathcal D}}$ and $\Phi_{\mathbb E_{\mathcal C}}$ both preserve them by Corollary~\ref{cor:adjoint-consequences}.
\end{proof}

\begin{example} 
\label{ex:isospectral-distinct}
Let $(\mathcal D,\mathbb E_0,\mathfrak s_0)$ be an extriangulated category with $\mathbb E_0\ne0$. Consider the product extriangulated category $\mathcal D\times\mathcal D$ with extension bifunctor
\[
\mathbb E=\mathbb E_0\oplus\mathbb E_0.
\]
Define additive sub-bifunctors
\[
\mathbb F_1=\mathbb E_0\oplus0,
\qquad
\mathbb F_2=0\oplus\mathbb E_0.
\]
Both are closed in the sense of Definition~\ref{def:closed-subfunctor}: they correspond to product structures in which one factor carries the original extriangulated structure and the other carries the split structure. The full bifunctor and the zero sub-bifunctor are closed, and their direct sum in the product is closed.

The two sub-bifunctors have the same marked Ext-spectrum. Indeed, the swap automorphism of $\mathcal D\times\mathcal D$ interchanges the two factors and induces an isomorphism between the marked pairs for $\mathbb F_1$ and those for $\mathbb F_2$.

However, $\mathbb F_1\ne\mathbb F_2$, and neither is preradical-induced. To see this, choose objects $C,A\in\mathcal D$ with $G:=\mathbb E_0(C,A)\ne0$. In the product category, take the diagonal objects $(C,C)$ and $(A,A)$. Then
\[
\mathbb E((C,C),(A,A))=G\oplus G,
\]
and
\[
\mathbb F_1((C,C),(A,A))=G\oplus0,
\qquad
\mathbb F_2((C,C),(A,A))=0\oplus G.
\]
The swap automorphism of $G\oplus G$ sends $G\oplus0$ to $0\oplus G$. Hence neither $G\oplus0$ nor $0\oplus G$ is fully invariant in $G\oplus G$. By Theorem~\ref{thm:characterization}, neither $\mathbb F_1$ nor $\mathbb F_2$ is preradical-induced.

This example shows simultaneously that not every closed sub-bifunctor is preradical-induced, and that the marked Ext-spectrum does not distinguish all arbitrary sub-bifunctors. It does not contradict Corollary~\ref{cor:isospectral-induced}, since neither sub-bifunctor is induced.
\end{example}

\section{Closed Preradicals and the Extriangulated Hull}
\label{sec:closed-preradicals-and-hull}

\subsection{Closed preradicals}
\label{sec:closed-preradicals-def}

Let $(\mathcal{C}, \mathbb{E}, \mathfrak{s})$ be an extriangulated category, where $\mathbb{E}$ takes values in $\mathbf{Ab}$. For a preradical $\sigma$ on $\mathbf{Ab}$, we denote by
\[
\mathbb{E}_\sigma := \sigma \circ \mathbb{E}
\]
the induced sub-bifunctor, which is biadditive by the construction in Section~\ref{sec:prerad-induced-subfunctors}, and by $\mathfrak{s}_\sigma$ the realization correspondence $\mathfrak{s}$ restricted to $\mathbb{E}_\sigma$.

\begin{definition}[Closed preradical]
\label{def:closed-preradical}
A preradical $\sigma$ on $\mathbf{Ab}$ is \textbf{$\mathbb{E}$-closed} if the induced sub-bifunctor $\mathbb{E}_\sigma$ is closed in the sense of Definition~\ref{def:closed-subfunctor}; equivalently, if the restricted triple $(\mathcal{C}, \mathbb{E}_\sigma, \mathfrak{s}_\sigma)$ is extriangulated. We denote by
\[
{\mathbb E}\text{-}\mathrm{pr}_{cl}
\]
the class of $\mathbb{E}$-closed preradicals.
\end{definition}

We record a single technical lemma on realizations of deflations. It shows that membership in a sub-bifunctor is independent of the chosen realization.

\begin{lemma}[Realizations of a deflation]
\label{lem:realizations-deflation}
Let $\mathbb{F} \subseteq \mathbb{E}$ be a biadditive sub-bifunctor. Suppose that two $\mathbb{E}$-triangles
\[
A \longrightarrow B \xrightarrow{\;d\;} C
\qquad\text{and}\qquad
A' \longrightarrow B \xrightarrow{\;d\;} C
\]
realize extensions $\delta \in \mathbb{E}(C,A)$ and $\delta' \in \mathbb{E}(C,A')$, respectively. Then
\[
\delta \in \mathbb{F}(C,A)
\quad\Longleftrightarrow\quad
\delta' \in \mathbb{F}(C,A').
\]
Thus membership of a realization in $\mathbb F$ is a property of the deflation $d$.
\end{lemma}

\begin{proof}
Apply axiom (ET3)$^{\mathrm{op}}$ of extriangulated categories to the pair of $\mathbb{E}$-triangles over the common deflation $d$, with the identity morphisms $1_B\colon B\to B$ and $1_C\colon C\to C$. We obtain a morphism $a\colon A\to A'$ such that
\[
a_*\delta = \delta'
\qquad\text{in }\mathbb{E}(C,A').
\]
If $\delta \in \mathbb{F}(C,A)$, then naturality of the sub-bifunctor $\mathbb{F}$ gives
\[
\delta' = a_*\delta \in \mathbb{F}(C,A').
\]
Conversely, applying the same argument with the roles of the two triangles exchanged yields a morphism $a'\colon A'\to A$ such that $a'_*\delta' = \delta$. If $\delta' \in \mathbb{F}(C,A')$, then $\delta = a'_*\delta' \in \mathbb{F}(C,A)$.
\end{proof}

\begin{corollary}[Intersections of closed sub-bifunctors]
\label{cor:intersection-closed}
Let $(\mathbb{F}_i)_{i\in I}$ be an admissible family of biadditive sub-bifunctors of $\mathbb{E}$. Then the deflations of the pointwise intersection $\bigcap_{i\in I}\mathbb{F}_i$ are exactly the ambient $\mathbb E$-deflations that are $\mathbb F_i$-deflations for every $i\in I$. Consequently, if every $\mathbb{F}_i$ is closed, then their intersection is closed. The intersection over the empty family is $\mathbb{E}$.
\end{corollary}

\begin{proof}
The inclusion from left to right is immediate: a $(\bigcap_i\mathbb{F}_i)$-deflation is an $\mathbb{F}_i$-deflation for every $i$. Conversely, let $d\colon B\to C$ be an ambient deflation that is an $\mathbb F_i$-deflation for every $i$. Choose an ambient $\mathbb{E}$-triangle $A\to B\xrightarrow{d}C\dashrightarrow\delta$ realizing $d$. For each $i$, since $d$ is an $\mathbb{F}_i$-deflation, Lemma~\ref{lem:realizations-deflation} implies that $\delta\in\mathbb{F}_i(C,A)$. Hence $\delta\in\bigcap_i\mathbb{F}_i(C,A)$, so $d$ is a $(\bigcap_i\mathbb{F}_i)$-deflation.

If every $\mathbb{F}_i$ is closed, the class of common $\mathbb{F}_i$-deflations is an intersection of classes stable under composition, hence is itself stable under composition. By Theorem~\ref{thm:closed-induces-extri}, the intersection $\bigcap_i\mathbb{F}_i$ is closed. The empty intersection is $\mathbb{E}$ by convention.
\end{proof}

\begin{proposition}[Lattice-theoretic properties of closed preradicals]
\label{prop:closed-preradicals-lattice}
The class ${\mathbb E}\text{-}\mathrm{pr}_{cl}$ of $\mathbb{E}$-closed preradicals satisfies the following properties:
\begin{enumerate}
    \item[(i)] It contains the zero preradical $0$ and the identity preradical $\mathrm{Id}$.
    \item[(ii)] It is stable under pointwise infima of admissible families: if $(\sigma_i)_{i\in I}$ is an admissible family of $\mathbb{E}$-closed preradicals, then $\bigwedge_{i\in I}\sigma_i$ is $\mathbb{E}$-closed.
    \item[(iii)] It is stable under pointwise suprema of non-empty directed families: if $(\sigma_i)_{i\in I}$ is a non-empty directed family of $\mathbb{E}$-closed preradicals, then $\bigvee_{i\in I}\sigma_i$ is $\mathbb{E}$-closed.
    \item[(iv)] It is saturated with respect to the Ext-equivalence relation $\sim_{\mathbb{E}}$: if $\sigma\in{\mathbb E}\text{-}\mathrm{pr}_{cl}$ and $\tau\sim_{\mathbb{E}}\sigma$, then $\tau\in{\mathbb E}\text{-}\mathrm{pr}_{cl}$.
\end{enumerate}
We do not assert that arbitrary pointwise suprema of $\mathbb{E}$-closed preradicals are $\mathbb{E}$-closed.
\end{proposition}

\begin{proof}
(i) The zero preradical induces the zero sub-bifunctor, whose deflations are the split deflations, stable under composition. The identity preradical induces $\mathbb{E}$, which is closed by definition of the extriangulated category.

(ii) Let $(\sigma_i)_{i\in I}$ be an admissible family of $\mathbb{E}$-closed preradicals, and put $\sigma=\bigwedge_i\sigma_i$. By Corollary~\ref{cor:adjoint-consequences}(a), the induced sub-bifunctor is the pointwise intersection $\mathbb{E}_\sigma=\bigcap_i\mathbb{E}_{\sigma_i}$. By Corollary~\ref{cor:intersection-closed}, the $\mathbb{E}_\sigma$-deflations are exactly the common $\mathbb{E}_{\sigma_i}$-deflations. Since each $\mathbb{E}_{\sigma_i}$ is closed, each class of $\mathbb{E}_{\sigma_i}$-deflations is stable under composition. The common deflations, being an intersection of classes stable under composition, are also stable under composition. Hence $\mathbb{E}_\sigma$ is closed, so $\sigma$ is $\mathbb{E}$-closed.

(iii) Let $(\sigma_i)_{i\in I}$ be a non-empty directed family of $\mathbb{E}$-closed preradicals, and put $\sigma=\bigvee_i\sigma_i$. Pointwise, $\sigma(G)=\bigcup_i\sigma_i(G)$ for every abelian group $G$. Let $g\colon D\to B$ and $f\colon B\to C$ be two composable $\mathbb{E}_\sigma$-deflations. Choose realizations $A_g\to D\xrightarrow{g}B\dashrightarrow\delta_g$ and $A_f\to B\xrightarrow{f}C\dashrightarrow\delta_f$ with $\delta_g\in\mathbb E_{\sigma}(B,A_g)$ and $\delta_f\in\mathbb E_{\sigma}(C,A_f)$. Since $\sigma$ is the union of the directed family, there exist $i_1,i_2\in I$ with $\delta_g\in\mathbb E_{\sigma_{i_1}}(B,A_g)$ and $\delta_f\in\mathbb E_{\sigma_{i_2}}(C,A_f)$. By directedness, there exists $j\in I$ with $\sigma_{i_1}\le\sigma_j$ and $\sigma_{i_2}\le\sigma_j$. Hence both $\delta_g$ and $\delta_f$ belong to $\sigma_j$, so both $g$ and $f$ are $\mathbb{E}_{\sigma_j}$-deflations. Since $\sigma_j$ is $\mathbb{E}$-closed, the composition $fg$ is an $\mathbb{E}_{\sigma_j}$-deflation, hence an $\mathbb{E}_\sigma$-deflation. By Theorem~\ref{thm:closed-induces-extri}, $\sigma$ is $\mathbb{E}$-closed.

(iv) If $\sigma\in{\mathbb E}\text{-}\mathrm{pr}_{cl}$ and $\tau\sim_{\mathbb{E}}\sigma$, then $\mathbb{E}_\tau=\mathbb{E}_\sigma$. Since $\mathbb{E}_\sigma$ is closed, $\mathbb{E}_\tau$ is closed, so $\tau\in{\mathbb E}\text{-}\mathrm{pr}_{cl}$.
\end{proof}

\begin{remark} 
\label{rem:closure-system-closed-preradicals}
Proposition~\ref{prop:closed-preradicals-lattice} shows that ${\mathbb E}\text{-}\mathrm{pr}_{cl}$ is a closure system in the large partially ordered class $\mathbb Z\text{-}\mathrm{pr}$. In particular, it admits arbitrary infima, which are the pointwise infima computed in $\mathbb Z\text{-}\mathrm{pr}$, and the supremum of a family inside ${\mathbb E}\text{-}\mathrm{pr}_{cl}$ is the infimum of all closed preradicals dominating the family. The set-theoretic conventions of Remark~\ref{rem:size-prerad} apply throughout.All pointwise infima are computed in the lattice of subgroups of the corresponding abelian group, under the set-theoretic conventions of Remark~\ref{rem:size-prerad}. We do not identify the internal supremum with the pointwise supremum in $\mathbb Z\text{-}\mathrm{pr}$ without further justification.
\end{remark}

\subsection{Closed induced sub-bifunctors and Raggi intervals}
\label{sec:closed-induced-raggi}

Let $\operatorname{ClSub}(\mathbb{E})$ denote the class of closed additive sub-bifunctors of $\mathbb{E}$ in the sense of Definition~\ref{def:closed-subfunctor}. We define the class of \textbf{closed induced sub-bifunctors} as
\[
\operatorname{ClInd}(\mathbb{E}) := \operatorname{Ind}(\mathbb{E}) \cap \operatorname{ClSub}(\mathbb{E}).
\]
We may restrict the adjoint triple of Section~\ref{sec:adjoint-triple} to the closed setting. Let ${\mathbb E}\text{-}\mathrm{pr}_{cl}$ be the class of $\mathbb{E}$-closed preradicals introduced in Definition~\ref{def:closed-preradical}. Then the maps
\[
\alpha_{\mathbb{E}}^{\mathrm{cl}}\colon \operatorname{ClInd}(\mathbb{E}) \to {\mathbb E}\text{-}\mathrm{pr}_{cl},
\qquad
\Phi_{\mathbb{E}}^{\mathrm{cl}}\colon {\mathbb E}\text{-}\mathrm{pr}_{cl} \to \operatorname{ClInd}(\mathbb{E}),
\qquad
\omega_{\mathbb{E}}^{\mathrm{cl}}\colon \operatorname{ClInd}(\mathbb{E}) \to {\mathbb E}\text{-}\mathrm{pr}_{cl}
\]
still satisfy the triple adjunction
\[
\alpha_{\mathbb{E}}^{\mathrm{cl}} \dashv \Phi_{\mathbb{E}}^{\mathrm{cl}} \dashv \omega_{\mathbb{E}}^{\mathrm{cl}}.
\]
Indeed, if $\mathbb{F} \in \operatorname{ClInd}(\mathbb{E})$ is an induced and closed sub-bifunctor, then $\mathbb{F} = \mathbb{E}_\sigma$ for some preradical $\sigma$. By the properties of the simultaneous interval, the extremal preradicals $\alpha_{\mathbb{E}}(\mathbb{F})$ and $\omega_{\mathbb{E}}(\mathbb{F})$ both realize $\mathbb{F}$, meaning $\Phi_{\mathbb{E}}(\alpha_{\mathbb{E}}(\mathbb{F})) = \mathbb{F} = \Phi_{\mathbb{E}}(\omega_{\mathbb{E}}(\mathbb{F}))$. Since $\sigma$ is $\mathbb{E}$-closed and the class ${\mathbb E}\text{-}\mathrm{pr}_{cl}$ is saturated with respect to $\sim_{\mathbb{E}}$ (Proposition~\ref{prop:closed-preradicals-lattice}(iv)), the extremal preradicals $\alpha_{\mathbb{E}}(\mathbb{F})$ and $\omega_{\mathbb{E}}(\mathbb{F})$ must also be $\mathbb{E}$-closed. Thus, the order equivalences of Theorem~\ref{thm:adjoint-triple} are preserved by restriction.

From this restricted adjunction, we deduce the following structural results.

\begin{proposition}[Structure of closed preradicals]
\label{prop:structure-closed-preradicals}
The class of $\mathbb{E}$-closed preradicals admits the following descriptions:
\begin{enumerate}
    \item[(i)] It is the union of the Raggi intervals of closed induced sub-bifunctors:
    \[
    {\mathbb E}\text{-}\mathrm{pr}_{cl}
    =
    \bigcup_{\mathbb{F} \in \operatorname{ClInd}(\mathbb{E})}
    [\alpha_{\mathbb{E}}(\mathbb{F}),\,\omega_{\mathbb{E}}(\mathbb{F})].
    \]
    \item[(ii)] Its quotient by Ext-equivalence is isomorphic to the lattice of closed induced sub-bifunctors:
    \[
    {\mathbb E}\text{-}\mathrm{pr}_{cl} / \sim_{\mathbb{E}}
    \;\cong\;
    \operatorname{ClInd}(\mathbb{E}),
    \]
    as partially ordered classes (and as lattices with respect to the internal operations). In the framework of proper classes, one may use the canonical representatives (the minimal and maximal realizations) or the image $\operatorname{ClInd}(\mathbb{E})$ as a model of the quotient.
\end{enumerate}
\end{proposition}

\begin{proof}
Part (i) follows from the fact that every $\mathbb{E}$-closed preradical $\sigma$ induces a closed sub-bifunctor $\Phi_{\mathbb{E}}(\sigma) \in \operatorname{ClInd}(\mathbb{E})$. By Corollary~\ref{cor:adjoint-consequences}(b), $\sigma$ belongs to the interval $[\alpha_{\mathbb{E}}(\Phi_{\mathbb{E}}(\sigma)), \omega_{\mathbb{E}}(\Phi_{\mathbb{E}}(\sigma))]$. Conversely, any preradical in the interval of a closed induced sub-bifunctor is equivalent to an $\mathbb{E}$-closed preradical, and hence is itself $\mathbb{E}$-closed by saturation. Part (ii) is the restriction of the isomorphism $\mathbb Z\text{-}\mathrm{pr}/\!\sim_{\mathbb{E}} \cong \operatorname{Ind}(\mathbb{E})$ from Theorem~\ref{thm:induced-lattice-quotient} to the closed classes.
\end{proof}

\begin{remark} 
\label{rem:cautions-closed-setting}
We emphasize two important points. First, one must not substitute $\operatorname{ClInd}(\mathbb{E})$ by $\operatorname{ClSub}(\mathbb{E})$ in the restricted triple adjunction. The extremal preradicals associated with a closed but non-induced sub-bifunctor are not necessarily closed, and the adjunction may fail if one uses the whole class of closed sub-bifunctors. The correct domain for the adjunction is the intersection of the closed and the induced sub-bifunctors. Second, the operators $i_{\mathbb{E}}$ and $k_{\mathbb{E}}$ of Section~\ref{sec:approximations-congruences} preserve the class ${\mathbb E}\text{-}\mathrm{pr}_{cl}$. Indeed, for $\sigma \in {\mathbb E}\text{-}\mathrm{pr}_{cl}$, its interior and closure $i_{\mathbb{E}}(\sigma)$ and $k_{\mathbb{E}}(\sigma)$ have the same evaluation as $\sigma$, so they are also $\mathbb{E}$-closed. 
\end{remark}

\subsection{A universally closed family of preradicals}
\label{sec:universally-closed-family}

In this subsection, we exhibit a large family of preradicals that are $\mathbb{E}$-closed for \emph{every} extriangulated category.

Let $S$ be a multiplicatively closed subset of $\mathbb{Z} \setminus \{0\}$ containing $1$. For an abelian group $G$, define
\[
t_S(G) := \{x \in G : sx = 0 \text{ for some } s \in S\}.
\]
This is a preradical on $\mathbf{Ab}$. (The closure under addition follows from the fact that if $sx = 0$ and $ty = 0$, then $(st)(x+y) = 0$, and $st \in S$.)

\begin{theorem}[Universal closedness]
\label{thm:universal-closedness}
For any multiplicatively closed subset $S \subseteq \mathbb{Z} \setminus \{0\}$ containing $1$, the preradical $t_S$ is $\mathbb{E}$-closed in any extriangulated category $(\mathcal{C}, \mathbb{E}, \mathfrak{s})$.
\end{theorem}

\begin{proof}
By Theorem~\ref{thm:closed-induces-extri}, it suffices to show that the class of $t_S$-deflations is closed under composition. Let $g\colon D\to B$ and $f\colon B\to C$ be two $t_S$-deflations. This means their corresponding extensions $\delta_g \in \mathbb{E}(B, A_g)$ and $\delta_f \in \mathbb{E}(C, A_f)$ are annihilated by some elements of $S$. Let $s, t \in S$ be such that $s\delta_g = 0$ and $t\delta_f = 0$.

By the exactness of the Hom-sequences associated with an $\mathbb{E}$-triangle (see Section~\ref{sec:exact-extri}), the condition $s\delta_g = 0$ implies the existence of a morphism $u\colon B \to D$ such that $gu = s\cdot \mathrm{id}_B$. Similarly, the condition $t\delta_f = 0$ implies the existence of a morphism $v\colon C \to B$ such that $fv = t\cdot \mathrm{id}_C$.

We consider the composition $fg\colon D\to C$, which is an $\mathbb{E}$-deflation because the class of $\mathbb{E}$-deflations is closed under composition. We compute
\[
(fg)(uv) = f(gu)v = f(s\cdot \mathrm{id}_B)v = s\cdot fv = s(t\cdot \mathrm{id}_C) = (st)\cdot \mathrm{id}_C.
\]
Let $\delta_{fg} \in \mathbb{E}(C, A_{fg})$ be an extension realizing $fg$. By the exactness of the Hom-sequence for the $\mathbb{E}$-triangle realizing $fg$, the identity morphism $\mathrm{id}_C$ maps to $\delta_{fg}$ under the connecting morphism. The equality $(fg)(uv) = (st)\cdot \mathrm{id}_C$ then implies that
\[
st \cdot \delta_{fg} = 0.
\]
Since $s, t \in S$ and $S$ is multiplicatively closed, $st \in S$. Thus, the extension $\delta_{fg}$ is annihilated by an element of $S$, which means that the composition $fg$ is a $t_S$-deflation. Hence, the class of $t_S$-deflations is closed under composition, and $t_S$ is $\mathbb{E}$-closed.
\end{proof}

\begin{example} 
\label{ex:particular-universally-closed}
The following classical preradicals are universally closed:
\begin{itemize}
    \item The ordinary torsion preradical $t(G) = \{x \in G : nx = 0 \text{ for some } n \ge 1\}$, obtained by taking $S = \mathbb{Z} \setminus \{0\}$.
    \item The $p$-primary torsion preradical $t_p(G) = \{x \in G : p^n x = 0 \text{ for some } n \ge 1\}$, obtained by taking $S = \{p^n : n \ge 0\}$.
    \item The torsion preradical with respect to any set of primes $\mathcal{P}$, obtained by taking $S$ to be the multiplicative closure of $\mathcal{P}$.
\end{itemize}
The zero preradical $0$ (corresponding to $S = \{1\}$) and the identity preradical $\mathrm{Id}$ (which is trivially closed) are also universally closed. We do not claim that this list is exhaustive.
\end{example}

The bounded-torsion preradical $G\mapsto G[p]$ fails to be closed even on finite abelian $p$-groups, as the composite in Theorem~\ref{thm:sharpness-countable} shows for $m=1$.

\begin{example} 
\label{ex:fp-linear-categories}
In an $\mathbb{F}_p$-linear extriangulated category where every extension group is annihilated by $p$, the situation is simpler. Every extension group is an $\mathbb{F}_p$-vector space, and every preradical on $\mathbf{Ab}$ is determined on such vector spaces by its value on $\mathbb{F}_p$. By naturality with respect to maps from and to $\mathbb{F}_p$, the value $\sigma(V)$ for an $\mathbb{F}_p$-vector space $V$ is either $0$ or $V$ depending on whether $\sigma(\mathbb{F}_p)$ is $0$ or $\mathbb{F}_p$. Consequently, every preradical induces either the zero sub-bifunctor or the full bifunctor $\mathbb{E}$, and both are closed. In particular, every preradical is $\mathbb{E}$-closed in this setting.
\end{example}

\subsection{The Extriangulated Hull}
\label{sec:extriangulated-hull}

For each preradical $\sigma\in\mathbb Z\text{-}\mathrm{pr}$, define its \textbf{extriangulated hull} with respect to $\mathbb E$ by
\[
c_{\mathbb E}(\sigma)
:=
\bigwedge
\bigl\{
\tau\in{\mathbb E}\text{-}\mathrm{pr}_{cl}
:
\sigma\le\tau
\bigr\}.
\]
The family of closed preradicals dominating $\sigma$ is non-empty, since it contains the identity preradical $\mathrm{Id}$, which is $\mathbb E$-closed by Proposition~\ref{prop:closed-preradicals-lattice}(i). By Proposition~\ref{prop:closed-preradicals-lattice}(ii), this family is stable under pointwise infima of admissible families, so the infimum exists and is $\mathbb E$-closed. It clearly dominates $\sigma$. Hence $c_{\mathbb E}(\sigma)$ is the least $\mathbb E$-closed preradical dominating $\sigma$. If one wishes to avoid relying on the availability of this large family, the constructive theorem of Section~\ref{sec:iterative-construction} provides a direct proof of the existence of the minimum; the infimum formula is then interpreted pointwise.

\begin{proposition}[The extriangulated hull as a closure operator]
\label{prop:capsule-closure-operator}
The assignment $c_{\mathbb E}\colon\mathbb Z\text{-}\mathrm{pr}\to{\mathbb E}\text{-}\mathrm{pr}_{cl}$ satisfies the following properties:
\begin{enumerate}
    \item[(i)] \emph{Extensivity}: $\sigma\le c_{\mathbb E}(\sigma)$ for every $\sigma$.
    \item[(ii)] \emph{Monotonicity}: if $\sigma\le\tau$, then $c_{\mathbb E}(\sigma)\le c_{\mathbb E}(\tau)$.
    \item[(iii)] \emph{Idempotence}: $c_{\mathbb E}(c_{\mathbb E}(\sigma))=c_{\mathbb E}(\sigma)$ for every $\sigma$.
    \item[(iv)] \emph{Fixed points}: $\operatorname{Fix}(c_{\mathbb E})={\mathbb E}\text{-}\mathrm{pr}_{cl}$.
    \item[(v)] \emph{Left adjoint to the inclusion}: let $j\colon{\mathbb E}\text{-}\mathrm{pr}_{cl}\hookrightarrow\mathbb Z\text{-}\mathrm{pr}$ be the inclusion. Then $c_{\mathbb E}\dashv j$, i.e.
    \[
    c_{\mathbb E}(\sigma)\le\tau
    \quad\Longleftrightarrow\quad
    \sigma\le\tau
    \qquad
    (\tau\in{\mathbb E}\text{-}\mathrm{pr}_{cl}).
    \]
\end{enumerate}
\end{proposition}

\begin{proof}
All properties follow from the minimality of $c_{\mathbb E}(\sigma)$ as the least closed preradical dominating $\sigma$. Extensivity is part of the construction. For monotonicity, if $\sigma\le\tau$, then every closed preradical dominating $\tau$ also dominates $\sigma$; hence the infimum over the larger family is smaller, so $c_{\mathbb E}(\sigma)\le c_{\mathbb E}(\tau)$. For idempotence, $c_{\mathbb E}(\sigma)$ is closed, so it belongs to the family over which the infimum defining $c_{\mathbb E}(c_{\mathbb E}(\sigma))$ is taken; since it is the least element of that family, the infimum equals $c_{\mathbb E}(\sigma)$. For fixed points, if $\sigma$ is closed, then $\sigma$ itself belongs to the family and is its least element, so $c_{\mathbb E}(\sigma)=\sigma$; conversely, if $c_{\mathbb E}(\sigma)=\sigma$, then $\sigma$ is closed by construction. Finally, the universal property follows directly from minimality: if $c_{\mathbb E}(\sigma)\le\tau$ with $\tau$ closed, then $\sigma\le c_{\mathbb E}(\sigma)\le\tau$; conversely, if $\sigma\le\tau$ with $\tau$ closed, then $\tau$ belongs to the family defining $c_{\mathbb E}(\sigma)$, so $c_{\mathbb E}(\sigma)\le\tau$.
\end{proof}

\begin{corollary}[Internal lattice operations on closed preradicals]
\label{cor:lattice-operations-closed}
The class ${\mathbb E}\text{-}\mathrm{pr}_{cl}$ is a reflective subcategory of $\mathbb Z\text{-}\mathrm{pr}$ with reflector $c_{\mathbb E}$. Consequently:
\begin{enumerate}
    \item[(i)] The internal infima of families of closed preradicals coincide with their pointwise infima in $\mathbb Z\text{-}\mathrm{pr}$.
    \item[(ii)] The internal suprema of a family $(\sigma_i)_{i\in I}$ of closed preradicals are given by applying the hull to the pointwise supremum:
    \[
    \bigvee_{i\in I}^{\mathrm{cl}}\sigma_i
    =
    c_{\mathbb E}\Bigl(\bigvee_{i\in I}\sigma_i\Bigr).
    \]
\end{enumerate}
The internal supremum agrees with the pointwise supremum exactly when the latter is closed.
\end{corollary}

\begin{proof}
(i) The inclusion $j$ is a right adjoint, and right adjoints preserve limits (infima). Hence the internal infimum in ${\mathbb E}\text{-}\mathrm{pr}_{cl}$ coincides with the ambient infimum.

(ii) For any family $(\sigma_i)_{i\in I}$ in ${\mathbb E}\text{-}\mathrm{pr}_{cl}$, its internal supremum in the reflective subcategory is the least closed preradical dominating all $\sigma_i$. This is precisely $c_{\mathbb E}(\bigvee_i\sigma_i)$ by the universal property of Proposition~\ref{prop:capsule-closure-operator}(v).
\end{proof}

\begin{corollary}[Scott continuity of the hull]
\label{cor:scott-continuity}
Let $(\sigma_i)_{i\in I}$ be a non-empty directed family of preradicals. Then
\[
c_{\mathbb E}\Bigl(\bigvee_{i\in I}\sigma_i\Bigr)
=
\bigvee_{i\in I}c_{\mathbb E}(\sigma_i).
\]
\end{corollary}

\begin{proof}
By monotonicity of $c_{\mathbb E}$, the family $(c_{\mathbb E}(\sigma_i))_{i\in I}$ is directed. By Proposition~\ref{prop:closed-preradicals-lattice}(iii), its pointwise supremum is $\mathbb E$-closed. Moreover, it dominates $\bigvee_i\sigma_i$, since $\sigma_i\le c_{\mathbb E}(\sigma_i)$ for every $i$. By the minimality of $c_{\mathbb E}$ as the least closed preradical dominating its argument, we obtain
\[
c_{\mathbb E}\Bigl(\bigvee_{i\in I}\sigma_i\Bigr)
\le
\bigvee_{i\in I}c_{\mathbb E}(\sigma_i).
\]
Conversely, for each $i$, we have $\sigma_i\le\bigvee_j\sigma_j$, so monotonicity gives $c_{\mathbb E}(\sigma_i)\le c_{\mathbb E}(\bigvee_j\sigma_j)$. Taking the supremum over $i$ yields the reverse inequality. Hence equality holds.
\end{proof}

\begin{remark} 
\label{rem:scott-continuity-scope}
Corollary~\ref{cor:scott-continuity} asserts that $c_{\mathbb E}$ preserves directed suprema; in the terminology of order theory, it is Scott-continuous. For an arbitrary admissible family, the adjunction gives preservation of suprema computed internally in the closed class, as in Corollary~\ref{cor:lattice-operations-closed}(ii).
\end{remark}

\subsection{A Countable Construction of the Hull}
\label{sec:iterative-construction}

We introduce a one-step operator that adjoins exactly the extensions forced by compositions of selected deflations. The construction is intrinsic to the extriangulated category and respects the set-theoretic conventions of Remark~\ref{rem:size-prerad}.

\begin{definition}[One-step operator]
\label{def:one-step-operator}
Let $\sigma$ be a preradical on $\mathbf{Ab}$. Consider all pairs of composable $\mathbb E_\sigma$-deflations
\[
D \xrightarrow{\;g\;} B \xrightarrow{\;f\;} C.
\]
By the composition axiom of the ambient extriangulated structure, the composite $fg\colon D\to C$ is an $\mathbb E$-deflation. For each such composite, consider all $\mathbb E$-triangles
\[
A \longrightarrow D \xrightarrow{\;fg\;} C \dashrightarrow \delta
\]
with extension class $\delta\in\mathbb E(C,A)$. Let $\mathscr D_\sigma$ be the family of pairs
\[
\bigl(\mathbb E(C,A),\langle\delta\rangle\bigr),
\]
where $\langle\delta\rangle$ denotes the cyclic subgroup generated by $\delta$ in $\mathbb E(C,A)$.

Define the \textbf{one-step operator} $T_{\mathbb E}$ on preradicals by
\[
T_{\mathbb E}(\sigma)
:=
\sigma
\vee
\bigvee_{(G,H)\in\mathscr D_\sigma}
\alpha_H^G.
\]
The extremal preradical $\alpha_H^G$ is defined even when $H$ is not fully invariant in $G$; only the extensions required by composition, and their consequences under naturality, are adjoined. In particular, $H$ is not replaced by all of $G$.
\end{definition}

The definition is to be read under the conventions of Remark~\ref{rem:size-prerad}. For each fixed abelian group $K$, the summands $\alpha_H^G(K)$ are subgroups of $K$, and the pointwise join is computed inside the submodule lattice of $K$. The mere existence of a set of subgroups of $K$ does not by itself justify unrestricted quantification over proper classes; the family $\mathscr D_\sigma$ is part of the data of the construction.

\begin{proposition}[Properties of the one-step operator]
\label{prop:properties-one-step}
The operator $T_{\mathbb E}$ satisfies the following properties:
\begin{enumerate}
    \item[(i)] It is extensive: $\sigma\le T_{\mathbb E}(\sigma)$ for every $\sigma$.
    \item[(ii)] It is monotone: if $\sigma\le\tau$, then $T_{\mathbb E}(\sigma)\le T_{\mathbb E}(\tau)$.
    \item[(iii)] Its fixed points are exactly the $\mathbb E$-closed preradicals:
    \[
    T_{\mathbb E}(\sigma)=\sigma
    \quad\Longleftrightarrow\quad
    \sigma\in{\mathbb E}\text{-}\mathrm{pr}_{cl}.
    \]
\end{enumerate}
\end{proposition}

\begin{proof}
(i) This is immediate from the definition, since $T_{\mathbb E}(\sigma)$ is the join of $\sigma$ with other preradicals.

(ii) If $\sigma\le\tau$, then every $\mathbb E_\sigma$-deflation is an $\mathbb E_\tau$-deflation. Hence every pair of composable $\mathbb E_\sigma$-deflations is also a pair of composable $\mathbb E_\tau$-deflations, so $\mathscr D_\sigma\subseteq\mathscr D_\tau$. Taking the join over a larger family yields $T_{\mathbb E}(\sigma)\le T_{\mathbb E}(\tau)$.

(iii) Suppose first that $\sigma$ is $\mathbb E$-closed. Let $(G,H)\in\mathscr D_\sigma$, so $G=\mathbb E(C,A)$ and $H=\langle\delta\rangle$ for some extension $\delta$ arising from the composition $fg$ of two $\mathbb E_\sigma$-deflations. By closedness, the class of $\mathbb E_\sigma$-deflations is stable under composition, so $fg$ is an $\mathbb E_\sigma$-deflation. By Lemma~\ref{lem:realizations-deflation}, every realization of $fg$ has its extension class in $\sigma(G)$. In particular, $\delta\in\sigma(G)$, so $H\subseteq\sigma(G)$. By the universal property of $\alpha_H^G$ (Theorem~\ref{thm:raggi-interval}), this implies $\alpha_H^G\le\sigma$. Since this holds for every pair in $\mathscr D_\sigma$, we obtain $T_{\mathbb E}(\sigma)\le\sigma$. Together with extensivity, this gives $T_{\mathbb E}(\sigma)=\sigma$.

Conversely, suppose that $T_{\mathbb E}(\sigma)=\sigma$. Then for every $(G,H)\in\mathscr D_\sigma$, we have $\alpha_H^G\le\sigma$. By the universal property of $\alpha_H^G$, this implies $H\subseteq\sigma(G)$. Thus every extension realizing a composite of two $\mathbb E_\sigma$-deflations belongs to $\sigma$. Hence the composite of two $\mathbb E_\sigma$-deflations is again an $\mathbb E_\sigma$-deflation, so the class of $\mathbb E_\sigma$-deflations is stable under composition. By Theorem~\ref{thm:closed-induces-extri}, $\sigma$ is $\mathbb E$-closed.
\end{proof}

\begin{theorem}[Countable construction of the extriangulated hull]
\label{thm:countable-construction-hull}
For every preradical $\sigma$ on $\mathbf{Ab}$, define a sequence of preradicals by
\[
\sigma_0:=\sigma,
\qquad
\sigma_{n+1}:=T_{\mathbb E}(\sigma_n)
\quad\text{for }n\ge0.
\]
Then the extriangulated hull of $\sigma$ is the pointwise join of this sequence:
\[
c_{\mathbb E}(\sigma)
=
\bigvee_{n\ge0}\sigma_n.
\]
\end{theorem}

\begin{proof}
The sequence $(\sigma_n)_{n\ge0}$ is increasing by the extensivity of $T_{\mathbb E}$ (Proposition~\ref{prop:properties-one-step}(i)). Let
\[
\sigma_\omega:=\bigvee_{n\ge0}\sigma_n.
\]
Pointwise, for every abelian group $G$,
\[
\sigma_\omega(G)=\bigcup_{n\ge0}\sigma_n(G).
\]

We first show that $\sigma_\omega$ is $\mathbb E$-closed. Let
\[
D \xrightarrow{\;g\;} B \xrightarrow{\;f\;} C
\]
be two composable $\mathbb E_{\sigma_\omega}$-deflations. Since $g$ is an $\mathbb E_{\sigma_\omega}$-deflation, there exists an $\mathbb E$-triangle $A_g\to D\xrightarrow{g}B\dashrightarrow\delta_g$ with $\delta_g\in\mathbb E_{\sigma_\omega}(B,A_g)$. Because $\mathbb E_{\sigma_\omega}(B,A_g)=\bigcup_n\mathbb E_{\sigma_n}(B,A_g)$, there exists an index $n_1\ge0$ such that $\delta_g\in\mathbb E_{\sigma_{n_1}}(B,A_g)$. Similarly, there exists an index $n_2\ge0$ such that a realizing extension $\delta_f$ of $f$ belongs to $\mathbb E_{\sigma_{n_2}}(C,A_f)$. Let $k=\max(n_1,n_2)$. Then both $g$ and $f$ are $\mathbb E_{\sigma_k}$-deflations. By the definition of $T_{\mathbb E}$, the composite $fg$ is selected by $\sigma_{k+1}$, hence by $\sigma_\omega$. Therefore the class of $\mathbb E_{\sigma_\omega}$-deflations is stable under composition. By Theorem~\ref{thm:closed-induces-extri}, $\sigma_\omega$ is $\mathbb E$-closed.

Next, let $\tau$ be any $\mathbb E$-closed preradical dominating $\sigma$. We prove by induction that $\sigma_n\le\tau$ for every $n\ge0$. The base case $n=0$ is the assumption $\sigma\le\tau$. For the inductive step, suppose $\sigma_n\le\tau$. By monotonicity of $T_{\mathbb E}$ (Proposition~\ref{prop:properties-one-step}(ii)),
\[
\sigma_{n+1}
=
T_{\mathbb E}(\sigma_n)
\le
T_{\mathbb E}(\tau)
=
\tau,
\]
where the last equality uses that $\tau$ is $\mathbb E$-closed and Proposition~\ref{prop:properties-one-step}(iii). Thus $\sigma_n\le\tau$ for all $n$, and hence $\sigma_\omega\le\tau$.

Since $\sigma_\omega$ is $\mathbb E$-closed and dominates $\sigma$, and every $\mathbb E$-closed preradical dominating $\sigma$ dominates $\sigma_\omega$, it follows that $\sigma_\omega$ is the least $\mathbb E$-closed preradical dominating $\sigma$. By the definition of the extriangulated hull, $c_{\mathbb E}(\sigma)=\sigma_\omega$.
\end{proof}

\begin{remark} 
\label{rem:scope-countable-construction}
Theorem~\ref{thm:countable-construction-hull} shows that no iteration beyond the first infinite ordinal is needed to construct $c_{\mathbb E}(\sigma)$. This does not assert that the construction is a finite computational algorithm, nor that the first infinite stage is always the first point of stabilization for every preradical. A later subsection will show that, in general, no finite bound suffices.
\end{remark}

\subsection{Compatibility with Galois Connections}
\label{sec:compatibility-galois}

We use the restricted adjunction of Section~\ref{sec:closed-induced-raggi} to compare the hull on preradicals with the following operation on induced sub-bifunctors.

Define an operator on induced sub-bifunctors by
\[
h_{\mathbb E}(\mathbb F)
:=
\bigwedge
\bigl\{
\mathbb G\in\operatorname{ClInd}(\mathbb E)
:
\mathbb F\subseteq\mathbb G
\bigr\}.
\]
This is the least closed induced sub-bifunctor containing $\mathbb F$. The family is non-empty because it contains $\mathbb E$, and its infima are induced and closed by Section~\ref{sec:closed-induced-raggi} and Corollary~\ref{cor:intersection-closed}. We do not identify $h_{\mathbb E}$ with the closure operator on all sub-bifunctors: its domain is $\operatorname{Ind}(\mathbb E)$.

\begin{theorem}[Compatibility of hulls]
\label{thm:compatibility-hulls}
For every preradical $\sigma$, the following identities hold:
\[
\Phi_{\mathbb E}\bigl(c_{\mathbb E}(\sigma)\bigr)
=
h_{\mathbb E}\bigl(\Phi_{\mathbb E}(\sigma)\bigr),
\]
and
\[
c_{\mathbb E}(\sigma)
=
\sigma
\vee
\alpha_{\mathbb E}\bigl(h_{\mathbb E}(\Phi_{\mathbb E}(\sigma))\bigr).
\]
\end{theorem}

\begin{proof}
Let $\mathbb F=\Phi_{\mathbb E}(\sigma)$, let $\mathbb H=h_{\mathbb E}(\mathbb F)$, and put
\[
\eta:=\sigma\vee\alpha_{\mathbb E}(\mathbb H).
\]
Since $\mathbb H$ is induced, the adjunction $\alpha_{\mathbb E}\dashv\Phi_{\mathbb E}$ gives
\[
\Phi_{\mathbb E}\bigl(\alpha_{\mathbb E}(\mathbb H)\bigr)=\mathbb H.
\]
Because $\Phi_{\mathbb E}$ preserves pointwise suprema (Corollary~\ref{cor:adjoint-consequences}(a)), we obtain
\[
\Phi_{\mathbb E}(\eta)
=
\Phi_{\mathbb E}(\sigma)\vee\Phi_{\mathbb E}\bigl(\alpha_{\mathbb E}(\mathbb H)\bigr)
=
\mathbb F\vee\mathbb H
=
\mathbb H.
\]
Since $\mathbb H$ is closed, $\eta$ is $\mathbb E$-closed, and it clearly dominates $\sigma$. Now let $\tau$ be any $\mathbb E$-closed preradical dominating $\sigma$. Then $\Phi_{\mathbb E}(\tau)$ is a closed induced sub-bifunctor containing $\mathbb F$. By the minimality of $\mathbb H$, we have $\mathbb H\subseteq\Phi_{\mathbb E}(\tau)$. By the adjunction $\alpha_{\mathbb E}\dashv\Phi_{\mathbb E}$, this is equivalent to $\alpha_{\mathbb E}(\mathbb H)\le\tau$. Since $\tau$ also dominates $\sigma$, it dominates the join $\eta$. Hence $\eta$ is the least $\mathbb E$-closed preradical dominating $\sigma$, so $\eta=c_{\mathbb E}(\sigma)$. Applying $\Phi_{\mathbb E}$ to this identity and using $\Phi_{\mathbb E}(\eta)=\mathbb H$ yields the first identity.
\end{proof}

As immediate consequences, the hull respects the equivalence relation $\sim_{\mathbb E}$: if $\sigma\sim_{\mathbb E}\tau$, then $c_{\mathbb E}(\sigma)\sim_{\mathbb E}c_{\mathbb E}(\tau)$, because both sides have the same image under $\Phi_{\mathbb E}$ by Theorem~\ref{thm:compatibility-hulls}. For an induced sub-bifunctor $\mathbb F$, one has
\[
c_{\mathbb E}\bigl(\alpha_{\mathbb E}(\mathbb F)\bigr)
=
\alpha_{\mathbb E}\bigl(h_{\mathbb E}(\mathbb F)\bigr).
\]
We do not assert that hulls of equivalent preradicals are necessarily equal; only that they are $\mathbb E$-equivalent.

\subsection{Sharpness of the Countable Construction}
\label{sec:sharpness-countable}

In this subsection we show that the countable construction of Theorem~\ref{thm:countable-construction-hull} cannot be replaced by a finite one in general. Let $p$ be a prime and $m\ge1$. We use the preradical
\[
\sigma_{p^m}(G)=G[p^m]=\{x\in G:p^mx=0\},
\]
as in the preliminaries. We keep the notation carefully distinct throughout: $G[p^m]$ denotes the $p^m$-torsion subgroup of $G$, whereas $p^mG$ denotes the subgroup of $p^m$-multiples. Similarly, $\mathbb E[p^m]$ denotes the sub-bifunctor whose values are the $p^m$-torsion subgroups of the extension groups, whereas $p^m\mathbb E$ denotes the sub-bifunctor whose values are the subgroups of $p^m$-multiples. These are different sub-bifunctors in general.

\begin{theorem}[Sharpness of the countable bound]
\label{thm:sharpness-countable}
Let $(\mathcal C,\mathbb E,\mathfrak s)$ be an extriangulated category. Then
\[
T_{\mathbb E}(\sigma_{p^m})\le\sigma_{p^{2m}}.
\]
If $\mathcal C$ is $\mathbf{Ab}$, $\mathbf{FinAb}$, or the category of finite $p$-primary abelian groups, each with its usual exact structure, then equality holds:
\[
T_{\mathbb E}(\sigma_{p^m})=\sigma_{p^{2m}}.
\]
\end{theorem}

\begin{proof}[Proof of the upper bound]
Let
\[
D \xrightarrow{\;g\;} B \xrightarrow{\;f\;} C
\]
be two composable $\mathbb E_{\sigma_{p^m}}$-deflations. By the lifting property for extensions annihilated by $p^m$ recalled in Section~\ref{sec:exact-extri}, there exist morphisms $u\colon B\to D$ and $v\colon C\to B$ such that
\[
gu=p^m\cdot 1_B,
\qquad
fv=p^m\cdot 1_C.
\]
Composing, we obtain
\[
(fg)(uv)=f(gu)v=f(p^m\cdot 1_B)v=p^m\cdot fv=p^m\cdot(p^m\cdot 1_C)=p^{2m}\cdot 1_C.
\]
Now let $A\to D\xrightarrow{fg}C\dashrightarrow\delta$ be any realization of the composite $fg$. Applying the lifting property once more to this realization, the existence of a morphism $uv\colon C\to D$ satisfying $(fg)(uv)=p^{2m}\cdot 1_C$ implies that the extension class $\delta$ is annihilated by $p^{2m}$, i.e.\ $\delta\in\mathbb E(C,A)[p^{2m}]$.

By the universal property of the lower Raggi extremals (Theorem~\ref{thm:raggi-interval}), every summand $\alpha_H^G$ appearing in the definition of $T_{\mathbb E}(\sigma_{p^m})$ is dominated by $\sigma_{p^{2m}}$. The initial preradical $\sigma_{p^m}$ is also dominated by $\sigma_{p^{2m}}$, since $p^m$-torsion is contained in $p^{2m}$-torsion. Hence
\[
T_{\mathbb E}(\sigma_{p^m})\le\sigma_{p^{2m}}.
\]
\end{proof}

\begin{proof}[Proof of equality for $\mathbf{Ab}$, $\mathbf{FinAb}$, and finite $p$-primary groups]
Set $P_j=\mathbb Z/p^j\mathbb Z$ and consider the canonical projections
\[
P_{4m} \twoheadrightarrow P_{3m} \twoheadrightarrow P_{2m}.
\]
Each projection has kernel isomorphic to $P_m$, so its extension class in the corresponding Yoneda Ext group is annihilated by $p^m$. Thus both projections are $\mathbb E_{\sigma_{p^m}}$-deflations.

The composite $P_{4m}\to P_{2m}$ fits into the short exact sequence
\[
0 \longrightarrow P_{2m} \longrightarrow P_{4m} \longrightarrow P_{2m} \longrightarrow 0,
\]
whose extension class is a generator of
\[
\Ext^1_{\mathbb Z}(P_{2m},P_{2m})\cong P_{2m}.
\]
To see this, use the usual projective resolution of $P_{2m}$: identifying the inclusion $P_{2m}\hookrightarrow P_{4m}$ with $1\mapsto p^{2m}$ and the quotient $P_{4m}\twoheadrightarrow P_{2m}$ with the canonical projection, the extension class corresponds to $1$ modulo $p^{2m}$, which is a generator.

The groups $P_{4m}$, $P_{3m}$, $P_{2m}$ and the sequences above belong to all three categories under consideration. In the categories of finite abelian groups and finite $p$-primary abelian groups, the Yoneda Ext groups coincide with those computed in $\mathbf{Ab}$, because these categories are closed under extensions and the relevant conflations are the same.

By the definition of $T_{\mathbb E}$, the preradical $T_{\mathbb E}(\sigma_{p^m})$ contains the lower extremal $\alpha_H^G$ associated with the marked pair
\[
\bigl(G,H\bigr)
=
\bigl(\Ext^1(P_{2m},P_{2m}),\langle\delta\rangle\bigr),
\]
where $\delta$ is the class of the composite $P_{4m}\to P_{2m}$. Since $\delta$ is a generator of $G\cong P_{2m}$, the cyclic subgroup $H=\langle\delta\rangle$ equals all of $G$. Hence
\[
\alpha_H^G(G)=G,
\]
and by naturality with respect to the isomorphism $G\cong P_{2m}$, the preradical $T_{\mathbb E}(\sigma_{p^m})$ takes the full value $P_{2m}$ on $P_{2m}$.

Now let $G$ be an arbitrary abelian group and let $x\in G[p^{2m}]$. Since $x$ is annihilated by $p^{2m}$, there exists a morphism $f\colon P_{2m}\to G$ with $f(1)=x$. By naturality of $T_{\mathbb E}(\sigma_{p^m})$ and the fact that $T_{\mathbb E}(\sigma_{p^m})(P_{2m})=P_{2m}$, we obtain
\[
x=f(1)\in f\bigl(T_{\mathbb E}(\sigma_{p^m})(P_{2m})\bigr)\subseteq T_{\mathbb E}(\sigma_{p^m})(G).
\]
Hence $G[p^{2m}]\subseteq T_{\mathbb E}(\sigma_{p^m})(G)$ for every abelian group $G$, not only for finite ones. Combined with the upper bound, this gives
\[
T_{\mathbb E}(\sigma_{p^m})=\sigma_{p^{2m}}.
\]
\end{proof}

\begin{corollary}[Iterates and hull of $\sigma_p$]
\label{cor:iterates-sigma-p}
In each of the three categories $\mathbf{Ab}$, $\mathbf{FinAb}$, and finite $p$-primary abelian groups, with their usual exact structures, the following identities hold for every $n\ge0$:
\[
T_{\mathbb E}^{\,n}(\sigma_p)=\sigma_{p^{2^n}},
\qquad
c_{\mathbb E}(\sigma_p)=t_p.
\]
More generally, for every $m\ge1$,
\[
c_{\mathbb E}(\sigma_{p^m})=t_p.
\]
The chain
\[
\sigma_p
\le
\sigma_{p^2}
\le
\sigma_{p^4}
\le
\cdots
\le
\sigma_{p^{2^n}}
\le
\cdots
\]
is strictly increasing at each finite stage, and its union is $t_p$.
\end{corollary}

\begin{proof}
The identity $T_{\mathbb E}^{\,n}(\sigma_p)=\sigma_{p^{2^n}}$ follows by induction from Theorem~\ref{thm:sharpness-countable} with $m=2^n$. By Theorem~\ref{thm:countable-construction-hull},
\[
c_{\mathbb E}(\sigma_p)=\bigvee_{n\ge0}\sigma_{p^{2^n}}.
\]
Pointwise, the union of the subgroups $G[p^{2^n}]$ over $n\ge0$ is exactly the $p$-primary torsion subgroup
\[
t_p(G)=\{x\in G:p^Nx=0\text{ for some }N\ge1\}.
\]
Hence $c_{\mathbb E}(\sigma_p)=t_p$. The same argument applies to $\sigma_{p^m}$ for any $m\ge1$, since the iterates are $\sigma_{p^{m\cdot 2^n}}$ and their union is again $t_p$.

To see that the chain is strictly increasing at each finite stage, evaluate on $P_{2^{n+1}}$. The subgroup $P_{2^{n+1}}[p^{2^n}]$ is isomorphic to $P_{2^n}$, which is a proper subgroup of $P_{2^{n+1}}\cong P_{2^{n+1}}[p^{2^{n+1}}]$. Hence $\sigma_{p^{2^n}}(P_{2^{n+1}})\subsetneq\sigma_{p^{2^{n+1}}}(P_{2^{n+1}})$.
\end{proof}

\begin{remark} 
\label{rem:optimality-countable}
Corollary~\ref{cor:iterates-sigma-p} shows that no finite iterate $T_{\mathbb E}^{\,n}(\sigma_p)$ is fixed by $T_{\mathbb E}$: each finite stage is strictly dominated by the next. Consequently, the countable construction of Theorem~\ref{thm:countable-construction-hull} is optimal in the sense that no finite bound on the number of iterations suffices in general. The countable construction is therefore not merely a convenient device, but a sharp description of the extriangulated hull.

The argument above is independent of the classification of closed induced sub-bifunctors given in Theorem~\ref{thm:classification-closed-induced}; it relies only on the lifting property for $p^m$-torsion extensions and on the explicit computation of the relevant Yoneda classes. In particular, it provides a direct proof that $t_p$ is $\mathbb E$-closed in these categories, in accordance with Theorem~\ref{thm:universal-closedness}.
\end{remark}


\section{Applications to Finite Abelian Groups}
\label{sec:finite-abelian-groups}

\subsection{Preradical-Induced Sub-Bifunctors on Finite Abelian \texorpdfstring{$p$}{p}-Groups}
\label{sec:prerad-induced-p-groups}

Fix a prime $p$. Let $\mathcal{C}_p$ denote the category of finite $p$-primary abelian groups equipped with its canonical extriangulated structure given by the usual exact sequences. For $n\ge0$, set $P_n:=\mathbb Z/p^n\mathbb Z$, with the convention $P_0=0$. Let $\mathbb E:=\Ext^1_{\mathbb Z}$ restricted to $\mathcal{C}_p$. The inclusion $\mathcal{C}_p\hookrightarrow\mathbf{Ab}$ is closed under extensions, so the internal Yoneda extensions of $\mathcal{C}_p$ coincide with those computed in $\mathbf{Ab}$ between these objects. We use the standard identification
\[
\Ext^1_{\mathbb Z}(P_n,A)\cong A/p^nA,
\]
and in particular
\[
\Ext^1_{\mathbb Z}(P_n,P_m)\cong P_{\min(n,m)}.
\]

Every finite $p$-primary abelian group occurs, up to isomorphism, as a value of $\mathbb E$: if $H=\bigoplus_i P_{n_i}$, take $N\ge\max_i n_i$ and then $\mathbb E(H,P_N)\cong H$ (for $H=0$ the statement is immediate). Conversely, all values of $\mathbb E$ are groups of this class. Consequently, the $\mathbb E$-equivalence is determined by the values on the cyclic groups $P_n$, by additivity and naturality.

\begin{theorem}[Exponent sequences]
\label{thm:exponent-sequences}
The elements of $\operatorname{Ind}(\mathbb E)$ are in bijection with the sequences $(a_n)_{n\ge0}$ of integers satisfying
\[
a_0=0,
\qquad
a_n\le a_{n+1}\le a_n+1
\quad\text{for all }n\ge0.
\]
Every preradical inducing the sub-bifunctor associated with this sequence satisfies
\[
\sigma(P_n)=p^{a_n}P_n
\qquad\text{for every }n\ge0.
\]
The order on $\operatorname{Ind}(\mathbb E)$ is inverse to the pointwise order of the sequences: if $F_a$ and $F_b$ are the sub-bifunctors associated with $(a_n)$ and $(b_n)$, then
\[
F_a\subseteq F_b
\quad\Longleftrightarrow\quad
a_n\ge b_n \text{ for all }n.
\]
Infima and suprema of non-empty families correspond respectively to pointwise maxima and pointwise minima of the sequences. The extremal sequences are $a_n=n$ (corresponding to the zero sub-bifunctor) and $a_n=0$ (corresponding to the full bifunctor $\mathbb E$).
\end{theorem}

\begin{proof}
Every subgroup of $P_n$ has the form $p^{a_n}P_n$ for a unique integer $a_n$ with $0\le a_n\le n$. By naturality of $\sigma$ with respect to the projection $P_{n+1}\to P_n$, we obtain $a_n\le a_{n+1}$. The inclusion $P_n\hookrightarrow P_{n+1}$ sends $1$ to $p$, so it sends $p^{a_n}P_n$ onto $p^{a_n+1}P_{n+1}$. Naturality gives $p^{a_n+1}P_{n+1}\subseteq p^{a_{n+1}}P_{n+1}$, hence $a_{n+1}\le a_n+1$.

Conversely, suppose that $(a_n)$ satisfies $a_0=0$ and $a_n\le a_{n+1}\le a_n+1$ for all $n$. We verify the compatibility of the prescriptions $N_n:=p^{a_n}P_n\subseteq P_n$ for all pairs of cyclic groups. Let $f\colon P_n\to P_m$ be a morphism.

If $n\le m$, then $f(1)$ is annihilated by $p^n$, so $f(1)$ is a multiple of $p^{m-n}$. Hence
\[
f(N_n)=f(p^{a_n}P_n)=p^{a_n}f(P_n)\subseteq p^{a_n}p^{m-n}P_m=p^{a_n+m-n}P_m.
\]
Since $a_m\le a_n+m-n$, we obtain $f(N_n)\subseteq p^{a_m}P_m=N_m$.

If $n\ge m$, then $f$ factors through the canonical projection $P_n\to P_m$, and
\[
f(N_n)=f(p^{a_n}P_n)=p^{a_n}f(P_n)\subseteq p^{a_n}P_m.
\]
Since $a_n\ge a_m$, we obtain $p^{a_n}P_m\subseteq p^{a_m}P_m=N_m$.

Thus the family of prescribed values $(P_n,N_n)_{n\ge0}$ is compatible by condition~(c) of Theorem~\ref{thm:simultaneous-raggi}. By the simultaneous Raggi interval theorem (Theorem~\ref{thm:simultaneous-raggi}), there exists a preradical $\sigma$ on $\mathbf{Ab}$ realizing all these prescriptions. The additivity of $\sigma$ determines its values on all finite $p$-primary groups, and hence determines the induced sub-bifunctor $\mathbb E_\sigma$. This proves the existence part.

The order and the lattice operations are deduced by comparing cyclic subgroups: the inclusion $p^{a_n}P_n\subseteq p^{b_n}P_n$ holds if and only if $a_n\ge b_n$. Infima and suprema of non-empty families are computed pointwise inside each cyclic group, which yields pointwise maxima and minima of the sequences. The extremal sequences are $a_n=n$, for which $p^nP_n=0$, and $a_n=0$, for which $p^0P_n=P_n$. Each sequence is determined by its differences $a_{n+1}-a_n\in\{0,1\}$, which may be chosen independently. Hence
\[
|\operatorname{Ind}(\mathbb E)|=2^{\aleph_0}.
\]
\end{proof}

\begin{example}
\label{ex:sequences-classical-preradicals-p}
Several classical preradicals correspond to the following exponent sequences:
\begin{itemize}
    \item The identity preradical $\mathrm{Id}$ corresponds to $a_n=0$.
    \item The zero preradical corresponds to $a_n=n$.
    \item The preradical $G\mapsto p^rG$ corresponds to $a_n=\min(r,n)$.
    \item The preradical $G\mapsto G[p^s]$ corresponds to $a_n=\max(n-s,0)$.
\end{itemize}
We emphasize that the preradical $G\mapsto p^rG$ and the preradical $G\mapsto G[p^r]$ are distinct in general, and their exponent sequences differ: the first has $a_n=\min(r,n)$, while the second has $a_n=\max(n-r,0)$.
\end{example}

\subsection{Classification of Closed Induced Sub-Bifunctors}
\label{sec:classification-closed-induced}

We keep the notation of Section~\ref{sec:prerad-induced-p-groups}: $p$ is a prime, $\mathcal{C}_p$ is the category of finite $p$-primary abelian groups with its canonical exact structure, $P_n=\mathbb Z/p^n\mathbb Z$ for $n\ge0$ with $P_0=0$, and $\mathbb E=\Ext^1_{\mathbb Z}$ restricted to $\mathcal{C}_p$. Recall from Theorem~\ref{thm:exponent-sequences} that the elements of $\operatorname{Ind}(\mathbb E)$ are parametrized by exponent sequences $(a_n)_{n\ge0}$ satisfying $a_0=0$ and $a_n\le a_{n+1}\le a_n+1$, via $\sigma(P_n)=p^{a_n}P_n$.

\begin{theorem}[Classification of closed induced sub-bifunctors]
\label{thm:classification-closed-induced}
An induced sub-bifunctor $\mathbb F\in\operatorname{Ind}(\mathbb E)$ is closed if and only if there exists a unique $r\in\mathbb N_0\cup\{\infty\}$ such that
\[
\mathbb F=p^r\mathbb E,
\]
with the convention $p^\infty\mathbb E=0$. Equivalently, the corresponding exponent sequence is
\[
a_n=\min(r,n)
\qquad\text{for all }n\ge0,
\]
where $\min(\infty,n)=n$. Consequently,
\[
\operatorname{ClInd}(\mathbb E)\cong\bigl(\mathbb N_0\cup\{\infty\}\bigr)^{\mathrm{op}}.
\]
and there are only countably many closed induced sub-bifunctors.
\end{theorem}

\begin{proof}[Proof of sufficiency]
Let $r\in\mathbb N_0$ be finite. We first characterize the $p^r\mathbb E$-deflations. A deflation $f\colon B\twoheadrightarrow C$ with kernel $A$ has its extension class in $p^r\mathbb E(C,A)$ if and only if the induced map
\[
\Hom(P_j,f)\colon\Hom(P_j,B)\longrightarrow\Hom(P_j,C)
\]
is surjective for every $1\le j\le r$. For $r=0$ the condition is vacuous.

Indeed, by exactness of the $\Hom$-sequence associated with the conflation $A\rightarrowtail B\xrightarrow{f}C$ (Section~\ref{sec:exact-extri}), the map $\Hom(P_j,f)$ is surjective if and only if the connecting morphism
\[
\Hom(P_j,C)\longrightarrow\Ext^1_{\mathbb Z}(P_j,A)
\]
is zero. The image of a morphism $g\colon P_j\to C$ under the connecting morphism is the pullback of the extension class $\delta\in\Ext^1_{\mathbb Z}(C,A)$ along $g$. Hence the condition is equivalent to the vanishing of all pullbacks $g^*\delta$.

By finite decomposition of $C$ as a direct sum of cyclic groups $P_n$ and by additivity of $\Ext^1_{\mathbb Z}$, we may reduce to $C=P_n$.

If $n\le r$, the condition includes the identity morphism $1_{P_n}\colon P_n\to P_n$. Hence the pullback of $\delta$ along $1_{P_n}$ must vanish, which forces $\delta=0$. This is exactly the condition $\delta\in p^r\mathbb E(P_n,A)$, since $p^r\mathbb E(P_n,A)=0$ for $n\le r$.

If $n>r\ge1$, consider the pullback of $\delta$ along the inclusion
\[
\iota\colon P_r\longrightarrow P_n,
\qquad
\iota(1)=p^{n-r}.
\]
Under the standard identification $\Ext^1_{\mathbb Z}(P_n,A)\cong A/p^nA$, this pullback corresponds to the canonical reduction
\[
A/p^nA\longrightarrow A/p^rA.
\]
Its kernel is precisely $p^r(A/p^nA)$. Since $\Hom(P_r,P_n)$ is generated by $\iota$, the vanishing of $\iota^*\delta$ is equivalent to the vanishing of $g^*\delta$ for every morphism $g\colon P_r\to P_n$. Hence $\delta\in p^r\mathbb E(P_n,A)$ if and only if $\Hom(P_r,f)$ is surjective.

Every morphism $P_j\to P_n$ with $j\le r$ factors through the inclusion $\iota\colon P_r\to P_n$, because the image of $P_j$ in $P_n$ is contained in the unique subgroup of order $p^r$. Therefore, the surjectivity of $\Hom(P_r,f)$ implies the surjectivity of $\Hom(P_j,f)$ for every $1\le j\le r$. This proves the characterization.

Now the surjectivity of $\Hom(P_j,f)$ for a fixed $j$ is preserved under composition of deflations: if $f\colon B\to C$ and $g\colon C\to D$ both induce surjective maps on $\Hom(P_j,-)$, then so does $gf$. Hence the class of $p^r\mathbb E$-deflations is closed under composition for every finite $r$. By the Herschend--Liu--Nakaoka criterion (Theorem~\ref{thm:closed-induces-extri}), $p^r\mathbb E$ is closed.

The case $r=\infty$ corresponds to $p^\infty\mathbb E=0$, which is the split exact structure and is trivially closed.
\end{proof}

\begin{proof}[Proof of necessity]
Let $\mathbb F=\mathbb E_\sigma$ be a closed induced sub-bifunctor, and let $(a_n)_{n\ge0}$ be its exponent sequence, so that $\sigma(P_n)=p^{a_n}P_n$. If $\sigma(P_n)=0$ for all $n\ge0$, then $\mathbb F=0$ and the conclusion holds with $r=\infty$. Otherwise, let
\[
r:=\max\{n\ge0 : a_n=n\}.
\]
This maximum exists because $n-a_n$ is non-decreasing and eventually positive: by the inequalities $a_n\le a_{n+1}\le a_n+1$, the difference $n-a_n$ is non-decreasing, and if $a_k<k$ for some $k$, then $n-a_n\ge k-a_k\ge1$ for all $n\ge k$. By the defining property of $r$, we have $a_r=r$ and $a_{r+1}=r$. In particular,
\[
\sigma(P_{r+1})=p^rP_{r+1}.
\]
For $n\ge r$, the inequality $a_n\ge r$ holds, since $a_n\ge a_r=r$. Hence $\mathbb F\subseteq p^r\mathbb E$.

We now prove the reverse inclusion. For each $j\ge r+1$, consider the epimorphism
\[
f_j\colon P_{j+1}\oplus P_r\longrightarrow P_j,
\qquad
f_j(x,y):=x+p^{j-r}y \bmod p^j.
\]
This map is well-defined because $p^{j-r}\cdot p^r=p^j$. Its kernel is cyclic of order $p^{r+1}$, generated by
\[
z_j:=(-p^{j-r},1),
\]
where the second coordinate is read in $P_r$ (for $r=0$ this coordinate is zero). Indeed, $z_j$ belongs to the kernel, its first coordinate has order $p^{r+1}$ in $P_{j+1}$, and the quotient of the orders of the domain and codomain is $p^{r+1}$. Identifying the kernel with $P_{r+1}$ via the generator $z_j$, the class of the conflation
\[
0\longrightarrow P_{r+1}\xrightarrow{\;z_j\;}P_{j+1}\oplus P_r\xrightarrow{\;f_j\;}P_j\longrightarrow0
\]
corresponds to $-p^r\in P_{r+1}/p^jP_{r+1}=P_{r+1}$. To see this, lift $1\in P_j$ to $(1,0)\in P_{j+1}\oplus P_r$; then
\[
p^j(1,0)=(p^j,0)=(-p^r)\cdot(-p^{j-r},1)=-p^r z_j,
\]
where the equality holds in the kernel. Since $\sigma(P_{r+1})=p^rP_{r+1}$, the class belongs to $\sigma(P_{r+1})$, so each $f_j$ is an $\mathbb F$-deflation.

Fix $n\ge r+1$ and $m\ge1$. Compose the morphisms $f_j$ for $j=n,n+1,\dots,n+m-1$, adding identity morphisms on the leftover copies of $P_r$:
\[
P_{n+m}\oplus P_r^{\oplus m}
\longrightarrow
P_{n+m-1}\oplus P_r^{\oplus(m-1)}
\longrightarrow\cdots\longrightarrow
P_{n+1}\oplus P_r
\longrightarrow
P_n.
\]
Each arrow is $f_j\oplus\mathrm{Id}$ on the remaining copies. Identities and finite sums of $\mathbb F$-deflations are $\mathbb F$-deflations, by biadditivity and additive realization. The composition $q$ is an $\mathbb F$-deflation by closedness. Explicitly, after numbering the coordinates appropriately,
\[
q(x,y_1,\dots,y_m)=x+\sum_{i=1}^{m}p^{n+i-1-r}y_i \bmod p^n.
\]
In particular, for $K=\ker(q)$, the first coordinate of every element of $K$ is divisible by $p^{n-r}$ in $P_{n+m}$.

Define a morphism
\[
h\colon K\longrightarrow P_{m+r},
\qquad
h(x,y_1,\dots,y_m):=x/p^{n-r}\bmod p^{m+r}.
\]
The division is the inverse of the identification $P_{m+r}\cong p^{n-r}P_{n+m}$, so $h$ is well-defined. The class $\delta$ of the conflation
\[
0\longrightarrow K\longrightarrow P_{n+m}\oplus P_r^{\oplus m}\xrightarrow{\;q\;}P_n\longrightarrow0
\]
belongs to $\mathbb F(P_n,K)$, by Lemma~\ref{lem:realizations-deflation}. Under the identification $\Ext^1_{\mathbb Z}(P_n,K)\cong K/p^nK$, it is represented by $(p^n,0,\dots,0)$, obtained by multiplying the lift $(1,0,\dots,0)$ by $p^n$. Its pushforward $h_*\delta$ belongs to $\mathbb F(P_n,P_{m+r})$ by naturality of the sub-bifunctor, and corresponds to
\[
p^r\bmod p^nP_{m+r}.
\]
Choosing $m=n-r$, we obtain $m+r=n$, and hence $p^r\in\sigma(P_n)$ under the identification $\Ext^1_{\mathbb Z}(P_n,P_n)\cong P_n$. Therefore $a_n\le r$. Since we already knew $a_n\ge r$, we conclude $a_n=r$ for all $n\ge r+1$. For $n\le r$, we have $a_n=n$ by the definition of $r$. Hence
\[
a_n=\min(r,n)
\qquad\text{for all }n\ge0.
\]
By Theorem~\ref{thm:exponent-sequences}, this means $\mathbb F=p^r\mathbb E$.
\end{proof}

\subsection{Explicit Raggi Intervals and the Extriangulated Hull}
\label{sec:explicit-raggi-intervals-hull}

We keep the notation of Sections~\ref{sec:prerad-induced-p-groups} and~\ref{sec:classification-closed-induced}. For each finite $r\in\mathbb N_0$, define
\[
\lambda_r(G):=p^r t_p(G),
\qquad
\rho_r(G):=p^rG,
\]
for every abelian group $G$, where $t_p(G)$ denotes the $p$-primary torsion subgroup of $G$. We also define
\[
\rho_\infty(G):=\bigcap_{n\ge1}p^nG.
\]
For example, if $q\ne p$ is prime and $G=\mathbb Z/q\mathbb Z$, then $\rho_\infty(G)=G$, whereas the maximal divisible subgroup of $G$ is zero.

\begin{proposition}[Fibers over closed induced sub-bifunctors]
\label{prop:explicit-intervals}
The fibers of the evaluation map $\Phi_{\mathbb E}$ over the closed induced sub-bifunctors are the following simultaneous Raggi intervals:
\begin{enumerate}
    \item[(i)] for finite $r\ge0$,
    \[
    \Phi_{\mathbb E}^{-1}(p^r\mathbb E)=[\lambda_r,\rho_r];
    \]
    \item[(ii)] for $r=\infty$,
    \[
    \Phi_{\mathbb E}^{-1}(0)=[0,\rho_\infty].
    \]
\end{enumerate}
\end{proposition}

\begin{proof}
By Theorem~\ref{thm:exponent-sequences}, it suffices to prescribe the values $p^rP_n$ on the cyclic groups $P_n$, since every finite $p$-primary group is a direct sum of such cyclic groups and the preradical is additive.

\emph{The lower bound.}
Since $p^{\min(r,n)}P_n=p^rP_n$, we obtain
\[
\begin{aligned}
\alpha_{\mathbb E}(p^r\mathbb E)(G)
&=\sum_{n\geq1}\sum_{f\colon P_n\to G}f(p^rP_n)\\
&=p^r\sum_{n\geq1}\sum_{f\colon P_n\to G}f(P_n)\\
&=p^rt_p(G).
\end{aligned}
\]
Hence $\alpha_{\mathbb E}(p^r\mathbb E)=\lambda_r$.

\emph{The upper bound.} For $r=0$, the assertion is immediate, since $\rho_0=\mathrm{Id}$. Suppose that $r\geq1$. It is clear that $\rho_r$ belongs to the fiber, since $\rho_r(P_n)=p^rP_n=p^{\min(r,n)}P_n$ for every $n$. We show that every preradical in the fiber is dominated by $\rho_r$. Let $\sigma$ be a preradical with $\sigma(P_n)=p^{\min(r,n)}P_n$ for all $n$. Let $G$ be an abelian group and suppose $x\notin p^rG$. Then the class of $x$ in $G/p^rG$ is non-zero. Choose a non-zero character on the cyclic subgroup generated by this class, extend it to a morphism $h\colon G/p^rG\to\mathbb Q/\mathbb Z$ using the injectivity of $\mathbb Q/\mathbb Z$, and let $g\colon G\to\mathbb Q/\mathbb Z$ be the composition. The image of $g$ is contained in $(\mathbb Q/\mathbb Z)[p^r]\cong P_r$, so $g$ factors through a morphism $g'\colon G\to P_r$. Since $h(x+p^rG)\ne0$, we have $g'(x)\notin\sigma(P_r)=0$, and hence $x\notin\sigma(G)$. Therefore $\sigma(G)\subseteq p^rG=\rho_r(G)$, proving $\sigma\le\rho_r$. This establishes the description of the fiber for finite $r$.

In particular, the fiber over $\mathbb E$ is $[t_p,\mathrm{Id}]$.

\emph{The zero fiber.} For the zero sub-bifunctor, the same argument applied to each $n$ shows that every preradical in the fiber is contained in $\rho_\infty$. The preradical $\rho_\infty$ itself vanishes on every $P_n$ and hence belongs to the fiber. This gives $\Phi_{\mathbb E}^{-1}(0)=[0,\rho_\infty]$.

By Theorem~\ref{thm:classification-closed-induced}, the disjoint union of these fibers is precisely the class of $\mathbb E$-closed preradicals.
\end{proof}

\begin{theorem}[Explicit hull]
\label{thm:explicit-hull}
Let $\sigma$ be an arbitrary preradical on $\mathbf{Ab}$. Define
\[
r_p(\sigma):=\sup\{n\ge0:\sigma(P_n)=0\},
\]
with values in $\mathbb N_0\cup\{\infty\}$. If $r:=r_p(\sigma)<\infty$, then
\[
c_{\mathbb E}(\sigma)(G)=\sigma(G)+p^rt_p(G)
\]
for every abelian group $G$. If $r=\infty$, then $c_{\mathbb E}(\sigma)=\sigma$.
\end{theorem}

\begin{proof}
If $r$ is finite, then by the definition of $r$, we have $\sigma(P_{r+1})\ne0$ and $\sigma(P_n)=0$ for $n\le r$. By the inequalities of Theorem~\ref{thm:exponent-sequences}, this forces $a_{r+1}=r$ and $a_n\ge r$ for $n\ge r+1$. Hence the exponent sequence of $\sigma$ on the cyclic groups is bounded below by the sequence $\min(r,n)$. By Theorem~\ref{thm:classification-closed-induced}, the least closed induced sub-bifunctor dominating $\mathbb E_\sigma$ is $p^r\mathbb E$.

Indeed, $p^r\mathbb E$ dominates $\mathbb E_\sigma$ by the pointwise inequalities $a_n\ge\min(r,n)$, and no $p^s\mathbb E$ with $s>r$ dominates $\mathbb E_\sigma$, because evaluating on $\mathbb E(P_{r+1},P_{r+1})\cong P_{r+1}$ gives $\sigma(P_{r+1})=p^rP_{r+1}\not\subseteq p^sP_{r+1}=p^{\min(s,r+1)}P_{r+1}$ when $s>r$.

Applying the compatibility formula $c_{\mathbb E}(\sigma)=\sigma\vee\alpha_{\mathbb E}(h_{\mathbb E}(\Phi_{\mathbb E}(\sigma)))$ from Theorem~\ref{thm:compatibility-hulls} and the computation of the lower extremal $\alpha_{\mathbb E}(p^r\mathbb E)=\lambda_r$ from Proposition~\ref{prop:explicit-intervals}, we obtain
\[
c_{\mathbb E}(\sigma)(G)=\sigma(G)\vee\lambda_r(G)=\sigma(G)+p^rt_p(G).
\]
If $r=\infty$, then $\sigma(P_n)=0$ for all $n\ge0$, so $\mathbb E_\sigma=0$. The zero sub-bifunctor is already closed, and hence $c_{\mathbb E}(\sigma)=\sigma$.
\end{proof}

\begin{remark} 
\label{rem:scope-explicit-formulas}
The formulas above are equalities of preradicals on \emph{all} abelian groups, not only on the objects of $\mathcal{C}_p$. They follow from the naturality of preradicals and the explicit computation of the lower Raggi extremals on the cyclic groups.
\end{remark}

\begin{example} 
\label{ex:concrete-hulls-p}
We illustrate Theorem~\ref{thm:explicit-hull} with the following computations:
\begin{itemize}
    \item $c_{\mathbb E}\bigl(G\mapsto G[p^m]\bigr)=t_p$ for every $m\ge1$.
    \item $c_{\mathbb E}\bigl(G\mapsto p^a(G[p^b])\bigr)=p^at_p$ whenever $0\le a<b$.
    \item $c_{\mathbb E}\bigl(G\mapsto p^rG\bigr)=p^r(-)$ for every $r\in\mathbb N_0$, 
    
     $p^rG$ is already closed.
    \item $c_{\mathbb E}\bigl(G\mapsto G[q]\bigr)=G\mapsto G[q]$ for a prime $q\ne p$, because the values on the $p$-primary cyclic groups are all zero, so $r_p(\sigma)=\infty$.
\end{itemize}
In each case, the equality is to be understood as an identity of preradicals on the whole category $\mathbf{Ab}$, not merely as an identity on the objects of $\mathcal{C}_p$.
\end{example}

\subsection{Finite Abelian Groups}
\label{sec:primary-decomposition}

Let $\mathcal{C}=\mathbf{FinAb}$ be the category of all finite abelian groups equipped with its usual extriangulated structure, and let $\mathbb E=\Ext^1_{\mathbb Z}$ restricted to this category. For an object $C\in\mathcal{C}$ and a prime $p$, we write $C_p$ for the $p$-primary component of $C$, so that
\[
C\cong\bigoplus_p C_p
\]
with finite support. We keep this notation distinct from the notation $\mathcal{C}_p$ for the category of finite $p$-primary abelian groups. Every exact sequence in $\mathcal{C}$ decomposes component by component, and $\Ext^1_{\mathbb Z}(C_p,A_q)=0$ for distinct primes $p\ne q$. Hence the Ext-bifunctor decomposes as
\[
\mathbb E(C,A)\cong\bigoplus_p\Ext^1_{\mathbb Z}(C_p,A_p),
\]
with finite support.

\begin{theorem}[Classification of closed induced sub-bifunctors on $\mathbf{FinAb}$]
\label{thm:classification-finab}
The closed induced sub-bifunctors of $\mathbb E$ are exactly the sub-bifunctors of the form
\[
\mathbb F_{(r_p)}(C,A)=\bigoplus_p p^{r_p}\Ext^1_{\mathbb Z}(C_p,A_p),
\]
where $(r_p)_p$ ranges over families with
$r_p\in\mathbb N_0\cup\{\infty\}$, and $p^\infty H=0$
for finite $p$-primary groups $H$. Consequently, there
is an isomorphism of ordered classes
\[
\bigl(\mathbb E\text{-}\mathrm{pr}_{cl}\bigr)/{\sim_{\mathbb E}}\cong
\prod_{p\ \text{prime}}
\bigl(\mathbb N_0\cup\{\infty\}\bigr)^{\mathrm{op}}.
\]
\end{theorem}

\begin{proof}
\emph{Necessity.} Let $\mathbb F\in\operatorname{Ind}(\mathbb E)$ be closed. Restricting $\mathbb F$ to the full subcategory $\mathcal{C}_p$ of finite $p$-primary abelian groups, we obtain an induced sub-bifunctor $\mathbb F_p$ of the restriction $\mathbb E_p$ of $\mathbb E$ to $\mathcal{C}_p$. Two composable $\mathbb F_p$-deflations are $\mathbb F$-deflations in $\mathbf{FinAb}$. Their composite is again an $\mathbb F$-deflation, and its kernel is a finite $p$-group. Its kernel sequence therefore realizes a class in $\mathbb F_p$, proving closedness by Theorem~\ref{thm:closed-induces-extri}. By Theorem~\ref{thm:classification-closed-induced}, there exists $r_p\in\mathbb N_0\cup\{\infty\}$ such that
\[
\mathbb F_p=p^{r_p}\mathbb E_p.
\]
By biadditivity and the primary decomposition of the objects of $\mathcal{C}$, the values of $\mathbb F$ on all pairs $(C,A)$ are determined by its values on the primary components, yielding the decomposition stated in the theorem.

\emph{Sufficiency.} Given a family $(r_p)_p$, consider the preradical on $\mathbf{Ab}$ defined by
\[
\lambda_{(r_p)}(G):=\sum_{p\,:\,r_p<\infty}p^{r_p}t_p(G),
\]
where the sum is internal and direct. This is a well-defined preradical, as it is a pointwise sum of subfunctors of the identity. It induces the sub-bifunctor $\mathbb F_{(r_p)}$ on $\mathcal{C}$. A deflation in $\mathcal{C}$ is selected by $\mathbb F_{(r_p)}$ if and only if each of its primary components is selected by $p^{r_p}\mathbb E_p$. By Theorem~\ref{thm:classification-closed-induced}, each of these component classes is stable under composition, and hence the class of $\mathbb F_{(r_p)}$-deflations is stable under composition. By the Herschend--Liu--Nakaoka criterion (Theorem~\ref{thm:closed-induces-extri}), $\mathbb F_{(r_p)}$ is closed.

The order is inverse to the exponents, as can be verified on the cyclic groups $P_{p,n}=\mathbb Z/p^n\mathbb Z$. We emphasize that $\mathbf{FinAb}$ is not the product of the categories $\mathcal{C}_p$ without a support restriction; it is the category of families of finite support.
\end{proof}

\begin{corollary}[Explicit hull for $\mathbf{FinAb}$]
\label{cor:explicit-hull-finab}
For any preradical $\sigma$ on $\mathbf{Ab}$, define
\[
r_p(\sigma):=\sup\{n\ge0:\sigma(P_{p,n})=0\},
\]
with values in $\mathbb N_0\cup\{\infty\}$. Then the extriangulated hull of $\sigma$ with respect to $\mathbb E=\Ext^1_{\mathbf{FinAb}}$ is given by
\[
c_{\mathbb E}(\sigma)(G)
=
\sigma(G)+\sum_{p\,:\,r_p(\sigma)<\infty}p^{r_p(\sigma)}t_p(G)
\]
for every abelian group $G$.
\end{corollary}

\begin{proof}
By Theorem~\ref{thm:compatibility-hulls}, the hull $c_{\mathbb E}(\sigma)$ is the join of $\sigma$ with the lower extremal preradical of the least closed induced sub-bifunctor $h_{\mathbb E}(\Phi_{\mathbb E}(\sigma))$ dominating $\Phi_{\mathbb E}(\sigma)$. By Theorem~\ref{thm:classification-finab}, this least closed induced sub-bifunctor is determined component-wise by the exponents $r_p(\sigma)$, and it is precisely $\mathbb F_{(r_p(\sigma))}$.

The lower extremal preradical associated with $\mathbb F_{(r_p(\sigma))}$ is the preradical
\[
\lambda_{(r_p(\sigma))}(G)=\sum_{p\,:\,r_p(\sigma)<\infty}p^{r_p(\sigma)}t_p(G).
\]
Indeed, by naturality, the images of the marked values under all morphisms from the cyclic groups $P_{p,n}$ are contained in this preradical, and conversely, every element of $p^{r_p(\sigma)}t_p(G)$ is obtained as the image of an appropriate element of $p^{r_p(\sigma)}P_{p,n}$ under a morphism $P_{p,n}\to G$, as in the proof of Proposition~\ref{prop:explicit-intervals}. Applying the compatibility formula from Theorem~\ref{thm:compatibility-hulls},
\[
c_{\mathbb E}(\sigma)=\sigma\vee\alpha_{\mathbb E}\bigl(h_{\mathbb E}(\Phi_{\mathbb E}(\sigma))\bigr)=\sigma\vee\lambda_{(r_p(\sigma))},
\]
yields the stated formula.
\end{proof}

\begin{remark}
\label{rem:finab-remarks}
The hull formulas are equalities of preradicals on all abelian groups, not only on finite ones. The product decomposition of $\operatorname{ClInd}(\mathbb E)$ reflects the fact that closedness in $\mathbf{FinAb}$ is checked component-wise.
\end{remark}

\begin{example}
\label{ex:finab-hull-examples}
We illustrate the corollary with the following computations:
\begin{itemize}
    \item For $\sigma(G)=G[m]$ with $m\ge1$, we have $r_p(\sigma)=0$ for every prime $p\mid m$ and $r_p(\sigma)=\infty$ otherwise, so
    \[
    c_{\mathbb E}(\sigma)(G)=\sum_{p\mid m}t_p(G).
    \]
    \item For $\sigma(G)=p^rG$, one has $r_p(\sigma)=r$ and $r_q(\sigma)=0$ for $q\ne p$, since multiplication by $p^r$ is invertible on every finite $q$-group. All summands in the hull formula already lie in $p^rG$, so $c_{\mathbb E}(\sigma)=\sigma$.
\end{itemize}
\end{example}

\subsection{Comparison with the Classical Radical Hull}
\label{sec:comparison-radical-hull}

We write $\widehat{\sigma}$ for the classical radical hull recalled in Section~\ref{sec:prerad}.

\begin{proposition}[Radicals are closed]
\label{prop:radicals-closed}
Every radical $\tau$ on $\mathbf{Ab}$ is $\mathbb E$-closed with respect to $\mathcal{C}_p$ and with respect to $\mathbf{FinAb}$.
\end{proposition}

\begin{proof}
We first consider the case of $\mathcal{C}_p$. Write $\tau(P_n)=p^{a_n}P_n$ for each $n\ge0$. The radical property gives
\[
\tau\bigl(P_n/\tau(P_n)\bigr)=0
\qquad\text{for every }n,
\]
which, in terms of the exponent sequence, reads $a_{a_n}=a_n$. Let
\[
r:=\sup\{n\ge0:a_n=n\}.
\]
If $r=\infty$, then $a_n=n$ for all $n$, and $\tau$ induces the zero sub-bifunctor, which is closed. Suppose $r<\infty$. For $n>r$, the monotonicity of the exponent sequence gives $a_n\ge a_r=r$. On the other hand, the identity $a_{a_n}=a_n$ together with the definition of $r$ implies $a_n\le r$, since $a_n$ is itself an index at which the sequence attains its own value. Hence $a_n=r$ for every $n>r$. For $n\le r$, we have $a_n=n$ by the definition of $r$. Thus
\[
a_n=\min(r,n)
\qquad\text{for all }n\ge0.
\]
By Theorem~\ref{thm:classification-closed-induced}, $\tau$ is $\mathbb E$-closed with respect to $\mathcal{C}_p$.

For $\mathbf{FinAb}$, we apply the preceding argument to each prime component and use Theorem~\ref{thm:classification-finab}, which states that closedness in $\mathbf{FinAb}$ is checked component-wise. Hence every radical on $\mathbf{Ab}$ is $\mathbb E$-closed with respect to $\mathbf{FinAb}$.
\end{proof}

\begin{corollary}[Comparison of hulls]
\label{cor:comparison-hulls}
For each of the categories $\mathcal{C}_p$ and $\mathbf{FinAb}$, with their usual extriangulated structures, and for every preradical $\sigma$ on $\mathbf{Ab}$, the following inequalities and identities hold:
\[
\sigma\le c_{\mathbb E}(\sigma)\le\widehat{\sigma},
\]
and
\[
c_{\mathbb E}\bigl(\widehat{\sigma}\bigr)
=
\widehat{c_{\mathbb E}(\sigma)}
=
\widehat{\sigma}.
\]
In particular, $\widehat{\sigma}$ is a fixed point of the extriangulated hull $c_{\mathbb E}$.
\end{corollary}

\begin{proof}
By Proposition~\ref{prop:radicals-closed}, the radical $\widehat{\sigma}$ is $\mathbb E$-closed, and it dominates $\sigma$. By the minimality of $c_{\mathbb E}(\sigma)$ as the least $\mathbb E$-closed preradical dominating $\sigma$, we obtain $c_{\mathbb E}(\sigma)\le\widehat{\sigma}$. The inequality $\sigma\le c_{\mathbb E}(\sigma)$ is the extensivity of the hull.

For the identities, apply the classical radical hull to the chain $\sigma\le c_{\mathbb E}(\sigma)\le\widehat{\sigma}$. Since the radical hull is monotone and idempotent, we obtain
\[
\widehat{\sigma}
\le
\widehat{c_{\mathbb E}(\sigma)}
\le
\widehat{\widehat{\sigma}}
=
\widehat{\sigma}.
\]
Hence $\widehat{c_{\mathbb E}(\sigma)}=\widehat{\sigma}$. Since $\widehat{\sigma}$ is $\mathbb E$-closed, the hull of $\widehat{\sigma}$ is itself, so $c_{\mathbb E}(\widehat{\sigma})=\widehat{\sigma}$. This proves both identities.

We emphasize that this comparison relies on the specific structure of $\mathcal{C}_p$ and $\mathbf{FinAb}$. We do not assert that every radical is idempotent as a preradical, nor that the comparison holds for every extriangulated category.
\end{proof}

\begin{example} 
\label{ex:strict-inequality-radical-hull}
Let $q\ne p$ be a prime and consider the preradical $\sigma(G)=G[q]$ on $\mathbf{Ab}$. Restricted to $\mathcal{C}_p$, the values of $\sigma$ on the cyclic groups $P_n$ are all zero, since $P_n$ is $p$-primary and $q\ne p$. Hence $\sigma$ induces the zero sub-bifunctor on $\mathcal{C}_p$, which is closed, and
\[
c_{\mathbb E}(\sigma)=\sigma.
\]
On the other hand, the classical radical hull of $\sigma$ is the $q$-primary torsion preradical:
\[
\widehat{\sigma}=t_q.
\]
Since $t_q\ne\sigma$ (for instance, $t_q(\mathbb Z/q^2\mathbb Z)=\mathbb Z/q^2\mathbb Z$ while $\sigma(\mathbb Z/q^2\mathbb Z)=q(\mathbb Z/q^2\mathbb Z)$), we obtain the strict inequality
\[
c_{\mathbb E}(\sigma)=\sigma< t_q=\widehat{\sigma}.
\]
For the same $\sigma$ on $\mathbf{FinAb}$, Corollary~\ref{cor:explicit-hull-finab} gives $c_{\mathbb E}(\sigma)=t_q$.
\end{example}

\bibliography{biblio}
\bibliographystyle{amsplain}

\end{document}